\documentclass[11pt,a4paper]{article}
\usepackage[hmargin=26mm,top=24mm,bottom=25mm]{geometry}
\usepackage{amsmath,amssymb,amsthm,mathtools}
\usepackage{microtype}
\usepackage[hidelinks]{hyperref}
\hypersetup{
 pdftitle={The Halperin Conjecture and Negative Derivations of Weighted Artinian Complete Intersection Algebras},
 pdfauthor={Guorui Ma},
 pdfkeywords={graded complete intersection, derivation, Frobenius, ramification, rational homotopy}
}
\numberwithin{equation}{section}
\newcommand{\leadinto}{\par\nopagebreak[4]}
\newtheorem*{maina}{Main Theorem A}
\newtheorem*{mainb}{Main Theorem B}
\newtheorem*{halperin}{Corollary}

\newtheorem{theorem}{Theorem}[section]
\newtheorem{lemma}[theorem]{Lemma}
\newtheorem{proposition}[theorem]{Proposition}
\theoremstyle{definition}
\newtheorem{example}[theorem]{Example}
\theoremstyle{plain}
\newcommand{\Fam}{\mathcal H}
\DeclareMathOperator{\ord}{ord}
\DeclareMathOperator{\ev}{ev}

\newcommand{\Z}{\mathbb Z}
\newcommand{\Q}{\mathbb Q}
\newcommand{\G}{\mathcal G}
\newcommand{\dd}{\mathrm{d}}
\newcommand{\red}{\mathrm{red}}
\newcommand{\mm}{\mathfrak m}
\newcommand{\nn}{\mathfrak n}
\newcommand{\cO}{\mathcal O}
\newcommand{\cN}{\mathcal N}
\newcommand{\wt}[1]{\widetilde{#1}}
\newcommand{\hB}{\widehat B}
\newcommand{\hG}{\widehat{\mathcal G}}
\newcommand{\hf}{\widehat f}
\newcommand{\hh}{\widehat h}

\DeclareMathOperator{\Der}{Der}
\DeclareMathOperator{\Frac}{Frac}
\DeclareMathOperator{\Ann}{Ann}
\DeclareMathOperator{\Hom}{Hom}
\DeclareMathOperator{\Hilb}{Hilb}
\DeclareMathOperator{\im}{im}

\newcommand{\stref}[1]{\href{https://stacks.math.columbia.edu/tag/#1}{#1}}
\title{The Halperin Conjecture and Negative Derivations\\
of Weighted Artinian Complete Intersection Algebras}

\author{Guorui Ma\\[4pt]
\small Shanghai Institute for Mathematics and Interdisciplinary Sciences (SIMIS)\\
\small Research Institute of Intelligent Complex Systems, Fudan University\\
\small Shanghai 200433, China\\[2pt]
\small\href{mailto:mgr18@tsinghua.org.cn}{\texttt{mgr18@tsinghua.org.cn}}}
\date{14 December 2026}
\begin{document}
\maketitle
\begin{abstract}
We prove the Halperin conjecture in rational homotopy theory. For a Serre fibration of simply connected spaces whose fibre is rationally elliptic and has nonzero Euler characteristic, the rational cohomology Serre spectral sequence collapses at $E_2$. We deduce this from a vanishing theorem for derivations. If $A$ is a finite-dimensional graded complete intersection over a field $k$, defined by homogeneous equations in variables of positive integral weights, then every $k$-derivation of negative weight vanishes when $\operatorname{char}k=0$ or $\operatorname{char}k>\dim_k A$.
\end{abstract}

\section{Introduction}\label{intro}
We prove the Halperin conjecture on the collapse of the rational Serre spectral sequence, formulated in 1976 \cite[Section~39, Problem~1, p.~516]{FHT}. Meier \cite[Theorem~A, p.~332]{Meier} related the conjecture to the vanishing of negative-degree derivations of the cohomology algebra of the fibre. We establish this vanishing for all weighted Artinian complete intersections in characteristic zero by reduction to positive characteristic.

Let $k$ be a field and let $S=k[x_1,\ldots,x_n]$, $n\ge1$, with $\deg x_i=w_i\in\Z_{>0}$. Write $S_m$ for the span of the monomials $x^\alpha$ with $\sum_i w_i\alpha_i=m$. Let $f_i\in S_{d_i}$ with $0<d_1\le\cdots\le d_n$ and suppose that
\begin{equation}\label{mainsetup}
        I=(f_1,\ldots,f_n),\qquad A=S/I,\qquad \ell=\dim_k A<\infty.
\end{equation}
Then $f_1,\ldots,f_n$ form a regular sequence by Lemma~\ref{free}. Let $A_m$ be the image of $S_m$ in $A$, with $S_m=A_m=0$ for $m<0$. For $s\in\Z_{>0}$ write
\begin{equation}\label{defder}
 \Der_k(A)_{-s}=\{D\in\Der_k(A):D(A_m)\subseteq A_{m-s}\ \text{for all }m\ge0\},
\end{equation}
where $\Der_k(A)$ denotes the space of $k$-linear derivations of $A$. Put $\Der_k(A)_{<0}=\bigoplus_{s>0}\Der_k(A)_{-s}$.

\begin{maina}[Characteristic zero]
If $\operatorname{char} k=0$, then $\Der_k(A)_{-s}=0$ for every $s\in\Z_{>0}$.
\end{maina}

Recall that a simply connected space is rationally elliptic if its rational cohomology and rational homotopy both have finite total dimension.\leadinto
\begin{halperin}[Halperin's conjecture]
Let $X\to E\to B$ be a Serre fibration of simply connected spaces. If $X$ is rationally elliptic and $\chi(X)\ne0$, then the rational cohomology Serre spectral sequence collapses at $E_2$.
\end{halperin}
\begin{proof}
By Theorem~\ref{structure} and CW approximation as in Appendix~\ref{topapp}, $H^*(X;\Q)$ is a complete intersection on generators of positive even degrees. Its negative-degree derivations vanish by parity in odd degrees and by Main Theorem~A in even degrees. The case $H^*(X;\Q)=\Q$ is immediate. Since $B$ is simply connected, the monodromy is trivial and Lemma~\ref{meierlemma} applies.
\end{proof}

Theorem~\ref{equiv} in Appendix~\ref{topapp} establishes the equivalence of the conjecture and Main Theorem~A as universal statements. The next theorem holds over every field of positive characteristic.\leadinto
\begin{mainb}[Positive characteristic]
If $\operatorname{char} k=p>0$ and
\begin{equation}\label{lengthbound}
                   p>\ell=\frac{\prod_{i=1}^n d_i}{\prod_{i=1}^n w_i},
\end{equation}
then $\Der_k(A)_{-s}=0$ for every $s\in\Z_{>0}$.
\end{mainb}

The strict inequality in Main Theorem~B is necessary for a uniform bound. For $\deg x=1$ the algebra
\begin{equation}\label{boundary}
          k[x]/(x^p)
\end{equation}
has dimension $p$ and admits the derivation $\partial/\partial x$ of weight $-1$ (see also \cite[Remark~1.2]{CLYZ}). One might ask whether $p\nmid\ell$ suffices. The following family gives a negative answer in every positive characteristic.\leadinto
\begin{example}\label{wild}
Let $k$ have characteristic $p>0$. Give $S=k[x,y]$ the weights $\deg x=1$ and $\deg y=2$, and put
\begin{equation}\label{wilddef}
 f=xy^p,\qquad g=y^{p+1}+x^{2p+2},\qquad A=k[x,y]/(f,g).
\end{equation}
The identities
\[
 xg-yf=x^{2p+3},\qquad y^p g-x^{2p+1}f=y^{2p+1}
\]
show that $\dim_k A<\infty$. Since $\deg f=2p+1$ and $\deg g=2p+2$, Lemma~\ref{free} gives
\begin{equation}\label{wildlength}
 \dim_k A=\frac{(2p+1)(2p+2)}{2}=(2p+1)(p+1)\equiv1\pmod p .
\end{equation}
For $\delta=x\,\partial/\partial y$ one has
\[
 \delta(f)=px^2y^{p-1}=0,\qquad \delta(g)=(p+1)xy^p=f.
\]
Hence $\delta$ induces $D\in\Der_k(A)_{-1}$. Let $\bar x,\bar y$ denote the residue classes. Since $(f,g)\cap S_1=0$, we have $D(\bar y)=\bar x\ne0$. In fact
\[
  \Der_k(A)_{-1}=kD,\qquad \Der_k(A)_{-s}=0\quad(s\ge2).
\] A derivation $E$ of weight $-1$ satisfies $E(\bar x)=c$, $E(\bar y)=d\bar x$ for some $c,d\in k$. Differentiating $\bar x\bar y^p=0$ gives $c\bar y^p=0$. Since $2p<\deg f$, we have $\bar y^p\ne0$, so $c=0$. In weight $-2$, one has $E(\bar x)=0$ and $E(\bar y)=c\in k$. Differentiating $\bar y^{p+1}+\bar x^{2p+2}=0$ gives $c\bar y^p=0$ again. Lower weights give zero on both generators. For odd $p$ we also have $p\nmid 2(2p+1)(2p+2)$.
\end{example}

\medskip\noindent
\textit{Earlier results.}
Over $\Q$, Thomas \cite[Section~5, pp.~81--83]{Thomas} proved vanishing for at most two even-degree generators. For rational fibrations of finite type, Lupton \cite[Theorem~1 and the conventions following it, p.~149]{Lupton90} proved surjectivity of restriction to the fibre when $X$ is rationally elliptic, its homotopy Euler characteristic $\chi_\pi(X)$ is zero and $H^*(X;\Q)$ has three algebra generators. We recall the definition of $\chi_\pi$ in \eqref{chi}. The three-variable result for positively graded Artinian complete intersections over $\mathbb C$ is due to H.~Chen \cite[Theorem~3.1, p.~7]{Chen}, as recorded in \cite[Theorem~1.4, p.~2494]{CYZ}.

For any number of generators, Markl \cite[Theorem~3, p.~155]{Markl} proved the conjecture when the defining relations of the rational cohomology algebra of the fibre are also homogeneous for the ordinary grading in which each variable has degree one. Papadima and P\u{a}unescu \cite[abstract]{PP} proved vanishing in characteristic zero when $d_n$ is maximal and $C=S/(f_1,\ldots,f_{n-1})$ is reduced. Over an algebraically closed field of characteristic zero, Hauschild \cite[Theorems~3(i) and~4, pp.~33--35]{Hauschild} proved vanishing if one can choose homogeneous generators with $d_n$ maximal such that the Jacobian determinant $\Delta_f=\det(\partial f_i/\partial x_j)$ is a nonzerodivisor in
\[
     k[t,x_1,\ldots,x_n]/(f_1,\ldots,f_{n-1},f_n-t)\simeq C .
\]
As Hauschild \cite[p.~35]{Hauschild} observed, his criterion and that of Papadima and P\u{a}unescu are equivalent. Indeed, for a fixed presentation in characteristic zero, $C$ is finite free over $k[t]$ via $t\mapsto f_n$ by Lemma~\ref{free}. Hence $C$ is reduced if and only if $C_\eta=C\otimes_{k[t]}k(t)$ is reduced. This holds precisely when $C_\eta$ is a product of finite separable field extensions of $k(t)$, or equivalently when $\Omega_{C_\eta/k(t)}=0$. By \eqref{conormal} this module is the cokernel of the transposed Jacobian matrix, so it vanishes precisely when $\Delta_f$ is a unit in $C_\eta$. By freeness and finite rank this is equivalent to injectivity of multiplication by $\Delta_f$ on $C$.

For a fixed choice of generators the intermediate quotient may have nilpotents even when a change of generators makes it reduced. For example, in the standard grading on $\mathbb C[x,y]$, the pairs $(x^2,y^2)$ and $(x^2+y^2,y^2)$ generate the same ideal. The second pair has reduced intermediate quotient since $x^2+y^2$ is squarefree. The next example shows that even a change of graded presentation need not make the criterion applicable.\leadinto
\begin{example}\label{four}
Give $S=\mathbb C[x,y,z,w]$ the weights $(3,2,1,4)$. Put $a=x^2+y^3+z^6$ and
\[
 I=(a^2,\ y^7+z^2w^3,\ z^{15}+xw^3,\ w^4+16z^{16}).
\]
The only common zero is the origin. Indeed, if $z=0$, then $w=y=x=0$. Otherwise weighted scaling gives $z=1$. The last three equations then yield
\[
 |w|=2,\qquad |x|=1/8,\qquad |y|^3=2^{9/7}>1+1/64,
\]
contradicting $y^3=-1-x^2$. Thus $A=S/I$ is finite-dimensional, of length $1680$ by Lemma~\ref{free}. The four degrees are $12,14,15,16$. In the displayed order the class of $a$ is nonzero and has square zero in every quotient by a nonempty initial segment.

In fact, let $A=T/(g_1,\ldots,g_m)$ be any graded presentation by a positively weighted polynomial ring over $\mathbb C$, with the $g_i$ homogeneous and $\deg g_m$ maximal. Lift the images of the variables in $A$ homogeneously in both directions to obtain graded maps
\[
 S\xrightarrow{\alpha}T\xrightarrow{\beta} S
\]
commuting with the quotient maps to $A$. The composite fixes each variable of $S$, since its difference from the identity takes values in $I$ and $I$ has no nonzero element of degree below $12$. In particular, $\alpha(I)\subseteq(g_1,\ldots,g_m)$ and $\beta\alpha=\mathrm{id}_S$, so $\beta((g_1,\ldots,g_m))=I$. Setting $x=y=z=0$ sends $I$ to $(w^4)\subset\mathbb C[w]$. Since the $\beta(g_i)$ generate $I$, at least one of them restricts to a nonzero scalar multiple of $w^4$, of weight $16$. Hence $\deg g_m\ge16$. Now $\alpha(a)^2$ has degree $12$ and lies in $(g_1,\ldots,g_m)$, hence in $(g_1,\ldots,g_{m-1})$ by homogeneity. The image of $\alpha(a)$ is nonzero even in $A$. Thus the quotient by the first $m-1$ relations is never reduced.
\end{example}

Chen, Yau and Zuo \cite[Main Theorem~A, p.~2496]{CYZ} considered Artinian quotients of $\mathbb C[x_1,\ldots,x_n]$ by $m\ge n\ge2$ weighted homogeneous polynomials. With the weights ordered as $w_1\ge\cdots\ge w_n$, they proved vanishing when each of the $m$ degrees exceeds $(m-1)(w_1w_2)^{n-1}$. In the complete intersection case $m=n$, our Main Theorem~A removes this degree restriction.

Another case arises when the relations are the partial derivatives of a single weighted homogeneous polynomial $g$. Chen, Liu, Yau and Zuo \cite[Theorem~1.1]{CLYZ} proved vanishing for finite-dimensional Jacobian algebras in characteristic zero. Over $\mathbb C$, the author \cite[Main Theorem, p.~1]{MaJac} proved vanishing for the moduli algebra of an isolated weighted homogeneous hypersurface singularity. For an isolated critical point at the origin, the polynomial and analytic Jacobian quotients agree. Indeed, a nonzero common zero of the partial derivatives would give critical points arbitrarily close to the origin by weighted scaling. Thus the polynomial Jacobian ideal contains a power of $(x_1,\ldots,x_n)$ by the Nullstellensatz, and truncation identifies the two quotients. The weighted Euler identity $(\deg g)g=\sum_i w_i x_i\,\partial g/\partial x_i$ shows that adjoining $g$ to the Jacobian ideal leaves the quotient unchanged.

Let $G$ be a compact connected Lie group and $H$ a closed connected subgroup containing a maximal torus of $G$. Write $W(G)$ for the Weyl group of $G$. Shiga and Tezuka \cite[Section~6, p.~100, after Lemma~6.1]{ST} proved vanishing for $H^*(G/H;k)$ when $k$ is algebraically closed of characteristic $p$ and $p\nmid |W(G)|$. Their note added in proof \cite[p.~106]{ST} attributes Theorems~C and~C$'$ to L.~Smith and H.~G.~Munkholm and cites Smith's paper \cite{Smith}.

Aleksandrov \cite[p.~1]{Aleksandrov} published a proposed proof of vanishing for positively graded Artinian complete intersections. Chen, Liu, Yau and Zuo \cite[p.~3, footnote~1]{CLYZ} question the use of Corollary~7.6 in Section~8 of that paper (pp.~27--28). They point out that contracting an ideal to a subring and extending it back can increase the Krull dimension of the quotient. In our argument the contraction in \eqref{intersection} follows from freeness over the remaining parameters. The abstract of a paper by Aleksandrov listed as forthcoming \cite{AleksandrovVF} states the corresponding vanishing result for germs of zero-dimensional weighted homogeneous complete intersections. Neither of our proofs uses a vanishing result from these papers.

The difficulty in passing from one equation to the next is that all the intermediate quotients can be nonreduced, as in the displayed presentation of Example~\ref{four}. We compute K\"ahler differentials over the discrete valuation rings on the normalization of each reduced intermediate quotient. A common power of Frobenius converts the resulting valuation bounds into divisibility in the original quotients and kills the nilpotent errors. Proposition~\ref{division} uses this divisibility to preserve a nonzero solution of the derivation equations through successive divisions. In characteristic $p>0$, Theorem~\ref{tame} requires only separable residue field extensions and ramification indices prime to $p$ along the successive divisors. These conditions imply separability at the generic points, which by itself cannot replace either hypothesis (Examples~\ref{failure} and~\ref{insep}). The criterion can hold when $p\mid\ell$ (Example~\ref{axes}), whereas $p\nmid\ell$ alone does not imply vanishing (Example~\ref{wild}).

\section{Preliminaries}\label{prelim}
For the ordered equations in \eqref{mainsetup} put
\[
 J_0=(0),\qquad J_j=(f_1,\ldots,f_j)\quad(1\le j\le n),\qquad
 B_j=S/J_j\quad(0\le j\le n).
\]
Thus $B_0=S$ and $B_n=A$. We write $\sqrt J$ for the radical of an ideal $J$.

We first express $\ell$ as the rank of each intermediate quotient over the ring of the remaining parameters. For Main Theorem~B this rank bounds the field degrees in the calculation of differentials. A divisibility argument then brings the calculation back to the original quotients. For Main Theorem~A we need the same rank formula after specialization.
\subsection{Hilbert series and finite free modules}
For every nonnegatively graded module $M$ we set $M_a=0$ for $a<0$. Let $K$ be any field and put $S_K=K[x_1,\ldots,x_n]$ with the weights of Section~\ref{intro}. For a graded $K$-vector space $M=\bigoplus_{m\ge0} M_m$ with finite-dimensional components, let $\Hilb_M(z)=\sum_{m\ge0}(\dim_K M_m)z^m$ be its Hilbert series in the formal variable $z$.

An element $a$ of a commutative ring $R$ is a nonzerodivisor if $ax=0$ in $R$ implies $x=0$. A sequence $g_1,\ldots,g_n$ is \emph{regular} in $R$ if $(g_1,\ldots,g_n)\ne R$ and $g_i$ is a nonzerodivisor on $R/(g_1,\ldots,g_{i-1})$ for every $i$. A finite-dimensional quotient of $S_K$ by a homogeneous regular sequence of length $n$ is a weighted Artinian complete intersection. A module is finite free if it has a finite basis.

Fix $g_i\in(S_K)_{d_i}$ with $d_i>0$ and put $M=S_K/(g_1,\ldots,g_n)$. For $0\le j\le n$ define
\begin{equation}\label{parameter}
\begin{gathered}
 P_{j,K}=K[t_{j+1},\ldots,t_n],\qquad R_{j,K}=S_K/(g_1,\ldots,g_j),\\
 \theta_{j,K}\colon P_{j,K}\longrightarrow R_{j,K},\qquad
 t_l\longmapsto g_l+(g_1,\ldots,g_j)\quad(j<l\le n).
\end{gathered}
\end{equation}
Here the $t_l$ are indeterminates of degrees $d_l$ and $P_{n,K}=K$. In particular $R_{0,K}=S_K$ and $R_{n,K}=M$. Explicitly,
\begin{equation}\label{hilbdef}
 \Hilb_{R_{j,K}}(z):=\sum_{m=0}^{\infty}
 \dim_K\!\left(\frac{(S_K)_m}{\sum_{i=1}^j g_i(S_K)_{m-d_i}}\right)z^m .
\end{equation}

At each stage $j<n$ we need to cancel $g_{j+1}$ and to test divisibility by $g_{j+1}$ after localizing in the remaining parameters. Both operations follow from freeness over $P_{j,K}$. The rank of this free module gives the numerical bound in Main Theorem~B.\leadinto
\begin{lemma}\label{free}
If $\ell_K=\dim_K M<\infty$, then $g_1,\ldots,g_n$ is regular, each $\theta_{j,K}$ is injective, and $R_{j,K}$ is free of rank $\ell_K$ over $P_{j,K}$. Moreover
\begin{equation}\label{length}
 \Hilb_M(z)=\frac{\prod_{i=1}^n(1-z^{d_i})}{\prod_{i=1}^n(1-z^{w_i})},
 \qquad \ell_K=\frac{\prod_{i=1}^n d_i}{\prod_{i=1}^n w_i}.
\end{equation}
\end{lemma}
\begin{proof}
Set $\mm=(x_1,\ldots,x_n)$. Since the $g_l$ are homogeneous, the quotient $M=S_K/(g_1,\ldots,g_n)$ inherits the grading of $S_K$. By hypothesis, $M=\bigoplus_{m\ge0}M_m$ is finite-dimensional over $K$, so only finitely many of its graded components are nonzero. Choose $N\ge0$ such that $M_m=0$ for all $m>N$. For each $i$, the weight $w_i$ of $x_i$ is positive, so we can choose an integer $m_i>0$ with $m_iw_i>N$. The class of $x_i^{m_i}$ belongs to $M_{m_iw_i}=0$. Hence $x_i^{m_i}\in(g_1,\ldots,g_n)$ for every $i$. Since each $g_l$ has positive degree, we also have $(g_1,\ldots,g_n)\subseteq\mm$. It follows that $\sqrt{(g_1,\ldots,g_n)}=\mm$.

In the $n$-dimensional local ring $(S_K)_\mm$ these $n$ elements form a system of parameters, that is, their ideal has radical $\mm(S_K)_\mm$. Every system of parameters of a polynomial ring localized at a maximal ideal is regular \cite[Tags \stref{00ND} and \stref{02JN}]{Stacks}. For a nonzero homogeneous class $v$ in $R_{j,K}$ and $a\in S_K\setminus\mm$, the component of $av$ of degree $\deg v$ equals $a(0)v\ne0$. Thus a nonzero graded kernel of multiplication cannot vanish upon localization at $\mm$. Regularity follows in $S_K$.

For $1\le l\le n$ multiplication by $g_l$ gives an exact sequence in degree $m$,
\[
 0\longrightarrow(R_{l-1,K})_{m-d_l}
 \xrightarrow{\ \cdot g_l\ }(R_{l-1,K})_m
 \longrightarrow(R_{l,K})_m\longrightarrow0 .
\]
Multiplying the dimension identity by $z^m$ and summing over $m\ge0$ gives
\begin{equation}\label{hilbrecur}
 \Hilb_{R_{l,K}}(z)=(1-z^{d_l})\Hilb_{R_{l-1,K}}(z),\qquad
 \Hilb_{R_{0,K}}(z)=\prod_{i=1}^n(1-z^{w_i})^{-1}.
\end{equation}
Since $\Hilb_M(z)$ is a polynomial, \eqref{length} follows from $\ell_K=\Hilb_M(1)$ and $(1-z^a)/(1-z)=\sum_{i=0}^{a-1}z^i$ for $a\ge1$.

Choose homogeneous lifts $e_1,\ldots,e_{\ell_K}$ in $R_{j,K}$ of a homogeneous $K$-basis of $M$ with $e_1=1$. Write $a_i=\deg e_i$. Let $L$ be free over $P_{j,K}$ on symbols $u_i$ of degrees $a_i$. The graded map
\begin{equation}\label{basismap}
 L\longrightarrow R_{j,K},\qquad
 \sum_{i=1}^{\ell_K} q_i u_i\longmapsto
 \sum_{i=1}^{\ell_K}\theta_{j,K}(q_i)e_i
\end{equation}
is onto. In fact, in degree $m$ one has
\[
 (R_{j,K})_m=\sum_{a_i=m}Ke_i+
           \sum_{l=j+1}^n g_l(R_{j,K})_{m-d_l}.
\]
Induction on $m$ proves the assertion. By \eqref{hilbrecur},
\[
 \Hilb_{R_{j,K}}(z)=\Hilb_M(z)\prod_{l=j+1}^n (1-z^{d_l})^{-1}
       =\frac{\sum_{i=1}^{\ell_K} z^{a_i}}{\prod_{l=j+1}^n(1-z^{d_l})}
       =\Hilb_L(z).
\]
The map \eqref{basismap} is an isomorphism in each degree. Denote this isomorphism by $\psi$. For any $a\in\ker\theta_{j,K}$,
\[
           \psi(au_1)=\theta_{j,K}(a)e_1=0
       \quad\Longrightarrow\quad au_1=0
       \quad\Longrightarrow\quad a=0 ,
\]
where the last implication holds because $u_1$ is a basis vector of the free module $L$.
\end{proof}

For $g\in S_K$ put $\partial_i g=\partial g/\partial x_i$ and $\nabla g=(\partial_1g,\ldots,\partial_ng)$. For any $S_K$-algebra $R$, a polynomial or its gradient in an expression over $R$ means its image under the specified map $S_K\to R$, after differentiation in $S_K$. If $\operatorname{char}K=p>0$, let $q=p^r$ for an integer $r\ge1$. The $r$th iterate of Frobenius is $x\mapsto x^q$. For a column $U\in R^n$ define
\begin{equation}\label{pair}
 [g,U]_q=(\nabla g)^{[q]}U
          =\sum_{i=1}^n(\partial_i g)^q U_i\in R,
 \qquad (a_1,\ldots,a_n)^{[q]}=(a_1^q,\ldots,a_n^q).
\end{equation}

\subsection{Differentials and discrete valuation rings}\label{notation}
Throughout the algebraic arguments in Sections~\ref{prelim}--\ref{proof} and Appendices~\ref{second} and~\ref{examples}, all rings are commutative with identity and all ring homomorphisms preserve the identity. For a ring $R$, the nilradical $\sqrt{(0)}$ is the ideal of elements $a$ with $a^m=0$ for some $m\ge1$. Write $R_{\red}=R/\sqrt{(0)}$. A ring is reduced if $\sqrt{(0)}=0$. For a multiplicatively closed set $W$ in $R$, $W^{-1}R$ denotes the localization. For a prime ideal $\mathfrak p$, $R_{\mathfrak p}=(R\setminus\mathfrak p)^{-1}R$. For a domain $R$, $\Frac R$ denotes its fraction field. For a local ring $R$ with maximal ideal $\mm$, $R/\mm$ is its residue field. A finite $R$-algebra is an algebra finitely generated as an $R$-module. The integral closure of $R$ in an extension is the subring of elements integral over $R$, that is, elements satisfying a monic polynomial over $R$.

For a $k$-algebra $R$, $\Omega_{R/k}$ denotes the module of K\"ahler differentials. It is generated over $R$ by the symbols $\dd a$ for $a\in R$, subject to additivity, $\dd(ab)=a\,\dd b+b\,\dd a$ and $\dd c=0$ for $c\in k$. For every $k$-derivation $D$ of $R$ with values in an $R$-module $M$, there is a unique $R$-linear map $\Omega_{R/k}\to M$ sending $\dd a$ to $D(a)$.

In Proposition~\ref{local} we compute differentials in the function fields of the components of $B_j$ and then recover relations among polynomial gradients. Localization allows us to pass to these fields. The conormal sequence tells us which gradients to add when we lift a relation from a reduced quotient.\leadinto
\begin{lemma}\label{diff}
Let $R$ be a $k$-algebra and $W\subset R$ a multiplicatively closed subset. The natural map $W^{-1}\Omega_{R/k}\to\Omega_{W^{-1}R/k}$ is an isomorphism. For an ideal $J\subset R$ the sequence
\begin{equation}\label{conormal}
 J/J^2 \xrightarrow{\,a+J^2\mapsto\dd a\otimes1\,}
 \Omega_{R/k}\otimes_R R/J\longrightarrow \Omega_{(R/J)/k}\longrightarrow0
\end{equation}
is exact. These two assertions hold over any commutative base ring. If $L$ is a finite separable extension of a rational function field $k(z_1,\ldots,z_m)$ with the $z_i$ algebraically independent, then
$\Omega_{L/k}=\bigoplus_{i=1}^m L\,\dd z_i$.
\end{lemma}
\begin{proof}
The map $R\to W^{-1}R$ induces the map on differentials that sends $(\dd a)/w$ to $w^{-1}\dd(a/1)$. It is an isomorphism by \cite[Tag \stref{00RT}, part~(2)]{Stacks}. Its inverse is given by the quotient rule
\[
  \dd\!\left(\frac{a}{w}\right)
       \longmapsto \frac{\dd a}{w}-\frac{a\,\dd w}{w^2}
       \qquad(a\in R,\ w\in W).
\]
For $R\twoheadrightarrow R/J$, the map $\dd a\otimes1\mapsto\dd(a+J)$ is surjective. Its kernel is generated over $R/J$ by the elements $\dd a\otimes1$ with $a\in J$ \mbox{\cite[Tag \stref{00RU}]{Stacks}}. For $a,b\in J$, the product rule gives $\dd(ab)\otimes1=0$. Thus the map $a\mapsto\dd a\otimes1$ on $J$ factors through $J/J^2$, and its image is precisely this kernel. This proves the exactness of \eqref{conormal}.

To compute the differentials of $E=k(z_1,\ldots,z_m)$, put $P=k[z_1,\ldots,z_m]$ and $W=P\setminus\{0\}$. Since the $z_i$ are algebraically independent, $P$ is a polynomial ring. For $a\in P$ the product rule gives
\[
  \dd a=\sum_{i=1}^m\frac{\partial a}{\partial z_i}\,\dd z_i .
\]
Thus the $\dd z_i$ generate $\Omega_{P/k}$. If $\sum_i a_i\,\dd z_i=0$ with $a_i\in P$, the $P$-linear map induced by $\partial/\partial z_j$ sends this relation to $a_j=0$. This proves that the $\dd z_i$ form a basis \cite[Tag \stref{00RX}]{Stacks}. Since $E=W^{-1}P$, the first assertion of the lemma gives
\[
 \Omega_{E/k}\cong W^{-1}\Omega_{P/k}
       \cong W^{-1}\!\left(\bigoplus_{i=1}^m P\,\dd z_i\right)
       \cong \bigoplus_{i=1}^m E\,\dd z_i .
\]
The last isomorphism localizes each summand, sending $(a\,\dd z_i)/w$ to $(a/w)\,\dd z_i$.

By the primitive element theorem \cite[Tag \stref{030N}]{Stacks}, write $L=E[\theta]$ and let $g(X)=\sum_{a=0}^d b_a X^a$ be the minimal polynomial of $\theta$ over $E$. As $E[X]=W^{-1}P[X]$, the same calculation with the additional variable $X$ gives a basis $\dd z_1,\ldots,\dd z_m,\dd X$ of $\Omega_{E[X]/k}$ over $E[X]$. Apply \eqref{conormal} to $E[X]\twoheadrightarrow L$, $X\mapsto\theta$. The class of $g$ generates $(g)/(g^2)$, and $\dd g=g'(X)\,\dd X+\sum_a X^a\,\dd b_a$. Hence
\begin{equation}\label{primitive}
 \Omega_{L/k}\cong
 \frac{(\bigoplus_{i=1}^m L\,\dd z_i)\oplus L\,\dd X}
 {L\bigl(g'(\theta)\,\dd X+\sum_{a=0}^d \theta^a\,\dd b_a\bigr)} .
\end{equation}
The coefficient $g'(\theta)$ is nonzero by separability. Thus the relation eliminates $\dd X$ and its span meets $\bigoplus_i L\,\dd z_i$ only in zero. This also proves the assertion for $m=0$.
\end{proof}

A discrete valuation ring $V$ is a local principal ideal domain of dimension one. A generator $\pi$ of its maximal ideal is a uniformizer. For $x\in\Frac V$ define $\operatorname{ord}_V(0)=+\infty$ and $\operatorname{ord}_V(x)=a$ if $x=\pi^a v$ with $a\in\Z$ and $v\in V^\times$, the group of units of $V$.

Let $\cO$ be a discrete valuation ring with fraction field $F$, uniformizer $t$ and residue field $F_0=\cO/t\cO$. For a discrete valuation ring $V$ containing $\cO$ with maximal ideal $\mm_V$ satisfying $\mm_V\cap\cO=t\cO$, write $\kappa_V=V/\mm_V$. The ramification index and residue degree of $V$ over $\cO$ are
\[
                e_V=\ord_V(t),\qquad f_V=[\kappa_V:F_0].
\]
Let $L/F$ be a finite extension and let $N$ denote the integral closure of $\cO$ in $L$.

To deduce the branch conditions from the bound in Main Theorem~B, we need to bound both $e_V$ and $f_V$ by the degree of the field extension. At this point we do not yet know that the extensions arising from $B_j$ are separable.\leadinto
\begin{lemma}\label{dvr}
Suppose that $\cO$ is a localization of a finitely generated algebra over a field or that $L/F$ is separable. Then $N$ is finite over $\cO$. For each maximal ideal $\nn$ of $N$, the localization $V=N_\nn$ is a discrete valuation ring with $\nn\cap\cO=t\cO$ and
\begin{equation}\label{ef}
                         e_V f_V\le [L:F].
\end{equation}
\end{lemma}
\begin{proof}
If $\cO$ is a localization of a finitely generated algebra over a field, it is universally Japanese \cite[Tags \stref{0335} and \stref{032S}]{Stacks}. Applying this property to the identity map of the domain $\cO$ shows that $N$ is finite over $\cO$ for every finite extension $L/F$, including inseparable extensions \cite[Tags \stref{032R} and \stref{032F}]{Stacks}. In the separable case, finiteness also follows for an arbitrary discrete valuation ring from \cite[Tag \stref{032L}]{Stacks}.

Integrality gives $\nn\cap\cO=t\cO$ for every maximal ideal $\nn$ of $N$. The ring $N$ is a one-dimensional Noetherian normal domain by the dimension theorem for integral extensions and the definition of $N$. Hence $N_\nn$ is a discrete valuation ring \cite[Tag \stref{00PD}]{Stacks}. Its residue field is $N/\nn$, which is finite over $F_0$.

We next compute the rank of $N$ over $\cO$. We have $N[1/t]=L$. Indeed, for $\alpha\in L$ with minimal polynomial $X^d+\sum_{i<d}a_i X^i$ over $F$, choose $r\ge0$ so that $t^{r(d-i)}a_i\in\cO$ for every $i<d$. Then $t^r\alpha$ satisfies the monic polynomial $X^d+\sum_{i<d}t^{r(d-i)}a_iX^i$ over $\cO$. Thus $N$ is a finite torsion-free $\cO$-module of rank $[L:F]$. Since $\cO$ is a principal ideal domain, $N$ is free of this rank. It follows that $\dim_{F_0}(N/tN)=[L:F]$.

The Artinian ring $N/tN$ is the product of its localizations $V/tV$ at the maximal ideals of $N$. For a uniformizer $\pi$ of $V$ we have $tV=\pi^{e_V}V$. Multiplication by $\pi^a$ induces an isomorphism
\[
  \kappa_V\xrightarrow{\ \sim\ }\pi^a V/\pi^{a+1}V
            \qquad(0\le a<e_V).
\]
Each of these $e_V$ quotients has dimension $f_V$ over $F_0$. Summing over the local factors gives
\[
 [L:F]=\sum_{\nn}\dim_{F_0}(N_\nn/tN_\nn)
      =\sum_{\nn} e_{N_\nn} f_{N_\nn}.
\]
This proves \eqref{ef}. See also \cite[Tag \stref{09E5}]{Stacks} for the inequality and \cite[Tag \stref{09E8}]{Stacks} for the equality in the separable case.
\end{proof}

To use the last assertion of Lemma~\ref{diff} in Proposition~\ref{local}, we need separability of $L/F$. It suffices to find one branch with separable residue extension and invertible ramification index.\leadinto
\begin{lemma}\label{generic}
Suppose that $N$ is finite over $\cO$. If there is a maximal ideal $\nn$ of $N$ such that $V=N_\nn$ satisfies
\[
       \kappa_V/F_0\ \text{is separable}
       \qquad\text{and}\qquad e_V\cdot1_V\in V^\times ,
\]
then $L/F$ is separable.
\end{lemma}
\begin{proof}
As in the proof of Lemma~\ref{dvr}, finiteness of $N$ makes $V$ a discrete valuation ring. Let $\pi$ be a uniformizer of $V$ and put $M=\Omega_{V/\cO}$. Since $N$ is a finite $\cO$-algebra, the differentials of a finite set of algebra generators generate $\Omega_{N/\cO}$. Thus its localization $M$ is finite over $V$. Apply the conormal sequence \eqref{conormal} over $\cO$ to $V\twoheadrightarrow\kappa_V$ to obtain
\[
 \pi V/\pi^2V \longrightarrow M/\pi M
       \longrightarrow \Omega_{\kappa_V/\cO}\longrightarrow 0.
\]
The map $\cO\to\kappa_V$ has image $F_0$, so
$\Omega_{\kappa_V/\cO}=\Omega_{\kappa_V/F_0}=0$ by separability. The first map sends the class of $\pi$ to the class of $\dd\pi$. Nakayama's lemma therefore gives $M=V\,\dd\pi$.

Write $t=\pi^e v$ with $e=e_V$ and $v\in V^\times$. Choose $b\in V$ such that $\dd v=b\,\dd\pi$. In $M$ we have
\[
          0=\dd t=\pi^{e-1}(ev+\pi b)\,\dd\pi .
\]
The factor $ev+\pi b$ is a unit. Consequently $\pi^{e-1}M=0$. On inverting $\pi$, we obtain
\[
       0=L\otimes_V M=\Omega_{L/\cO}=\Omega_{L/F},
\]
where the last equality follows from $F=\cO[1/t]$ and the quotient rule. Since $L/F$ is finite, the vanishing of $\Omega_{L/F}$ implies separability \cite[Tag \stref{090W}]{Stacks}.
\end{proof}

\subsection{Divisibility of high powers}\label{highpowers}
We keep the discrete valuation ring $\cO$ with uniformizer $t$, residue field $F_0$ and fraction field $F$. Let $R$ be a finite free $\cO$-algebra of rank $\ell>0$, and set $T=R[1/t]$. For $y\in T$ write $\bar y$ for its image in $T_{\red}$. Freeness gives $R\hookrightarrow T$, so an element of $R$ that becomes nilpotent in $T$ was already nilpotent in $R$. We identify
\[
           R_{\red}\subseteq T_{\red}=R_{\red}[1/t].
\]

In Proposition~\ref{local} the coefficients of $\nabla f_l$ for $l>j+1$ have positive valuation on every branch of the normalization, but they may lie outside $R_{\red}$. We need divisibility by $t$ in $R$ itself. Part~\textup{(i)} supplies the divisibilities used in Appendix~\ref{second}. Part~\textup{(ii)} gives a uniform Frobenius power for Main Theorem~B, even when $R$ has nilpotents.\leadinto
\begin{lemma}\label{powers}
Let $\cN$ be a finite $\cO$-subalgebra of $T_{\red}$ containing $R_{\red}$. Let $c\in\sqrt{t\cN}$ and let $C\in T$ be any lift of $c$.
\begin{enumerate}
\renewcommand{\labelenumi}{\textup{(\roman{enumi})}}
\item For all sufficiently large integers $v$, one has $C^v\in tR$. The threshold may depend on $C$.
\item Suppose $\operatorname{char} F=p>0$. Choose $M\ge0$ with $t^M\cN\subseteq R_{\red}$. Choose integers $m\ge0$ and $r\ge1$ and put $q=p^{m+r}$, where
\[
           p^m\ge\ell(M+1),\qquad p^r\ge\ell.
\]
Then $C^q\in tR$ for every $c\in\sqrt{t\cN}$ and every lift $C$ of $c$. For $a=p^r$ and $a=q$, the rule
\begin{equation}\label{phi}
        \Phi_a\colon T_{\red}\longrightarrow T,\qquad
              \bar y\longmapsto y^a
\end{equation}
defines a ring homomorphism.
\end{enumerate}
\end{lemma}
\begin{proof}
For (i), choose $b\ge1$ such that $c^b\in t\cN$. The images of $C$ and $C^b/t$ in $T_{\red}$ are integral over $\cO$. If a monic polynomial $g\in\cO[X]$ satisfies $g(\bar y)=0$, then $g(y)$ is nilpotent, so a power of $g$ is a monic polynomial vanishing at $y$. Hence $R'=R[C,C^b/t]\subset T$ is finite over $R$. Clearing denominators in a finite set of $R$-module generators gives $t^dR'\subseteq R$ for some $d\ge0$. For $v\ge b(d+1)$ we obtain
\[
      C^v=t^{d+1}(C^b/t)^{d+1}C^{v-b(d+1)}
                \in t^{d+1}R'\subseteq tR.
\]

For (ii), an $M$ as in the statement exists by clearing denominators in a finite set of $\cO$-module generators of $\cN$. Since $\cN$ is torsion-free over $\cO$ and $\cN[1/t]=T_{\red}$, it is free of rank $\dim_F T_{\red}\le\ell$. Multiplication by $c$ is nilpotent on $\cN/t\cN$, an $F_0$-vector space of dimension at most $\ell$. The $\ell$th power of this endomorphism is zero. Evaluating that power at $1$ gives $c^\ell\in t\cN$, and hence
\[
         c^{p^m}\in t^{M+1}\cN\subseteq tR_{\red}.
\]
Similarly, every nilpotent element $y$ of $T$ satisfies $y^\ell=0$, by considering multiplication by $y$ on the $\ell$-dimensional $F$-vector space $T$. Thus $\bar y=\bar y'$ implies $y^a-(y')^a=(y-y')^a=0$ for both exponents in \eqref{phi}. The Frobenius homomorphisms therefore factor through $T_{\red}$ as asserted. Choose $z\in R$ such that $c^{p^m}=t\bar z$. Then
\begin{equation}\label{cpowerlift}
       C^q=\Phi_q(c)=\Phi_{p^r}(c^{p^m})=
          t^{p^r}z^{p^r}\in tR .
\end{equation}
\end{proof}

\subsection{Specialization}\label{specsection}
Let $\Lambda$ be a finitely generated $\Z$-subalgebra of a field of characteristic zero. For $a\in\Lambda\setminus\{0\}$ and $N\in\Z_{>0}$ put
\[
 \Lambda_0=(\Lambda\otimes_{\Z}\Q)[1/a],\qquad
 \Lambda_N=\Lambda[1/(aN!)] .
\]

For Main Theorem~A we will choose a residue characteristic larger than $\ell$ so that Main Theorem~B applies. In Appendix~\ref{second} we must also preserve nonzero coefficients of certain denominators. The number field specialization will be used in Appendix~\ref{topapp} to compare the assertion over $\Q$ with that over all fields of characteristic zero.\leadinto
\begin{lemma}\label{specialize}
There exist ring homomorphisms from $\Lambda$ to a number field and to a finite field of characteristic $p>N$, both sending $a$ to a nonzero element.
\end{lemma}
\begin{proof}
Both $\Lambda_0$ and $\Lambda_N$ are nonzero, since they embed in the given field of characteristic zero. Choose maximal ideals $\mm_i\subset\Lambda_i$ for $i=0,N$ and set
\[
 \sigma_i\colon\Lambda\longrightarrow\Lambda_i
       \twoheadrightarrow K_i=\Lambda_i/\mm_i .
\]
Apply the Nullstellensatz over $\Q$ \cite[Tag \stref{00FV}]{Stacks} to $\Lambda_0$. For $\Lambda_N$ use that $\Z$ is Jacobson and that closed points of a finite type $\Z$-scheme map to closed points with finite residue field extensions \cite[Tags \stref{00G4} and \stref{00GB}]{Stacks}. Thus
\[
 [K_0:\Q]<\infty,\qquad
 \mm_N\cap\Z=(p),\qquad [K_N:\Z/p\Z]<\infty
\]
for a prime $p$. The assertions follow from
$a\in\Lambda_i^\times$ for $i=0,N$ and $N!\in\Lambda_N^\times$, which implies $p\nmid N!$.
\end{proof}

For a ring homomorphism $\sigma\colon\Lambda\to K$ to a field, let $g^\sigma\in S_K=K[x_1,\ldots,x_n]$ denote the result of applying $\sigma$ to the coefficients of $g\in\Lambda[x_1,\ldots,x_n]$. Give $S_K$ the original weights $w_i$.

A nonzero value of a derivation can become zero in the specialized quotient. To obtain a contradiction to Main Theorem~B we must preserve both the dimension of the algebra and at least one nonzero value of the derivation. We do this by recording polynomial identities and a linear functional on a single graded component.\leadinto
\begin{lemma}\label{descent}
Let $k$ be a field of characteristic zero and let
\[
  S=k[x_1,\ldots,x_n],\qquad I=(f_1,\ldots,f_n),\qquad
  A=S/I=\bigoplus_{m\ge0}A_m
\]
be as in \eqref{mainsetup}, with $\dim_k A=\ell$. Suppose that $D\colon A\to A$ is a nonzero $k$-derivation of weight $-s$, where $s$ is a positive integer. Choose $Y_i\in S_{w_i-s}$ such that $D(x_i+I)=Y_i+I$.

There exists a finitely generated $\Z$-subalgebra $\Lambda\subseteq k$ containing the coefficients of all $f_i$ and $Y_i$ with the following property. For every field $K$ and every ring homomorphism $\sigma\colon\Lambda\to K$, put
\[
 I^\sigma=(f_1^\sigma,\ldots,f_n^\sigma)\subseteq S_K,\qquad
 A^\sigma=S_K/I^\sigma .
\]
Then $\dim_K A^\sigma=\ell$, and the assignments
\[
 D^\sigma(x_i+I^\sigma)=Y_i^\sigma+I^\sigma\qquad(1\le i\le n)
\]
define a nonzero $K$-derivation of weight $-s$ on $A^\sigma$.
\end{lemma}
\begin{proof}
Since the classes of the $x_i$ generate $A$ as a $k$-algebra and $D\ne0$, we have $Y_{i_0}\notin I$ for some $i_0$. Put $m=w_{i_0}-s$. The argument at the beginning of the proof of Lemma~\ref{free} gives integers $m_i\ge1$ with $x_i^{m_i}\in I$. Also, applying $D$ to $f_i+I=0$ and using the product rule gives $\sum_j(\partial_j f_i)Y_j\in I$. Thus there exist polynomials $a_{il},b_{il}\in S$ such that
\begin{equation}\label{jac}
 x_i^{m_i}=\sum_{l=1}^n a_{il} f_l,\qquad
 \sum_{j=1}^n(\partial_j f_i)Y_j=\sum_{l=1}^n b_{il} f_l .
\end{equation}
The class of $Y_{i_0}$ in $S_m/(I\cap S_m)$ is nonzero. Extend it to a basis and take the coordinate functional corresponding to this basis vector. Its composite with the quotient map is a $k$-linear form $\lambda\colon S_m\to k$ satisfying
\begin{equation}\label{nonzero}
 \lambda(Y_{i_0})=1,\qquad
 \lambda(x^\alpha f_l)=0\quad
  \left(\sum_i w_i\alpha_i=m-d_l,\quad 1\le l\le n\right).
\end{equation}
For any polynomial $g$ denote its set of coefficients by $\operatorname{coeff}(g)$. Define
\[
 \begin{aligned}
 \mathcal C&=\bigcup_{1\le i,l\le n}\bigl(\operatorname{coeff}(f_i)\cup
     \operatorname{coeff}(Y_i)\cup\operatorname{coeff}(a_{il})\cup
     \operatorname{coeff}(b_{il})\bigr),\\
 \Lambda&=\Z\bigl[\mathcal C\cup
       \{\lambda(x^\alpha):\alpha\in\Z_{\ge0}^n,\ \textstyle\sum_i w_i\alpha_i=m\}\bigr]\subset k .
 \end{aligned}
\]
The set of generators of $\Lambda$ is finite because the weights are positive and there are only finitely many monomials of weight $m$. For any $\sigma\colon\Lambda\to K$, apply $\sigma$ to the coefficients of both identities in \eqref{jac}. Formal differentiation commutes with this operation, so
\[
 x_i^{m_i}\in I^\sigma,\qquad
 \left(\sum_j Y_j^\sigma\partial_j\right)(I^\sigma)\subseteq I^\sigma.
\]
The first set of relations shows that the classes of the monomials $x^\alpha$ with $0\le\alpha_i<m_i$ for all $i$ span $A^\sigma$. In particular, $A^\sigma$ is finite-dimensional. Since $f_i^\sigma\in(S_K)_{d_i}$, Lemma~\ref{free} gives $\dim_K A^\sigma=\prod_i d_i/\prod_i w_i=\ell$. The inclusion above shows that $\sum_j Y_j^\sigma\partial_j$ induces $D^\sigma$ on $A^\sigma$. Each $Y_j^\sigma$ lies in $(S_K)_{w_j-s}$, so this derivation lowers weights by $s$.

It remains to show that $Y_{i_0}^\sigma\notin I^\sigma$. Define $\lambda^\sigma\colon(S_K)_m\to K$ on the monomial basis by $\lambda^\sigma(x^\alpha)=\sigma(\lambda(x^\alpha))$ and extend it $K$-linearly. Take any $v\in I^\sigma\cap(S_K)_m$ and write $v=\sum_l u_l f_l^\sigma$ with $u_l\in S_K$. Decompose $u_l=\sum_{r\ge0}u_{l,r}$ with $u_{l,r}\in(S_K)_r$, setting $u_{l,r}=0$ for $r<0$. Each product $u_{l,r}f_l^\sigma$ has weight $r+d_l$ if it is nonzero. Taking the component of weight $m$ on both sides gives
\[
              v=\sum_{l=1}^n u_{l,m-d_l} f_l^\sigma .
\]
Expanding the $u_{l,m-d_l}$ in monomials gives one inclusion in the following equality. The reverse inclusion holds because every displayed product belongs to $I^\sigma$ and has weight $m$ or is zero.
\begin{equation}\label{spanm}
 I^\sigma\cap (S_K)_m=
 \sum_{l=1}^n\,\sum_{\substack{\alpha\in\Z_{\ge0}^n\\\sum_i w_i\alpha_i=m-d_l}}
           K x^\alpha f_l^\sigma .
\end{equation}
Applying $\sigma$ to \eqref{nonzero} gives $\lambda^\sigma(x^\alpha f_l^\sigma)=0$ for every term in \eqref{spanm} and $\lambda^\sigma(Y_{i_0}^\sigma)=1$. Thus $\lambda^\sigma$ vanishes on $I^\sigma\cap(S_K)_m$ but does not vanish on $Y_{i_0}^\sigma$. Consequently
\[
        D^\sigma(x_{i_0}+I^\sigma)=Y_{i_0}^\sigma+I^\sigma\ne0.
\]
\end{proof}

\section{Proofs of the Main Theorems}\label{proof}
\subsection{Differentials of generators of radical ideals}\label{s1}
Retain the notation of \eqref{mainsetup} and put $P_j=P_{j,k}$ with $g_i=f_i$ in \eqref{parameter}. Thus $B_j=R_{j,k}$, $P_n=k$, and Lemma~\ref{free} gives
\begin{equation}\label{freeBj}
       \theta_{j,k}\colon P_j\hookrightarrow B_j,\qquad
       B_j\simeq P_j^{\,\ell}\quad\text{as }P_j\text{-modules}.
\end{equation}
We identify $P_j$ with its image when working in $B_j$.

Put $L_0=\varnothing$ and $L_j=\{i\in\{1,\ldots,n\}:w_i\le d_j\}$ for $j\ge1$. Set $S^{(j)}=k[x_i:i\in L_j]$. If $l\le j$ and $w_i>d_j$, then $w_i>d_l$, so $x_i$ occurs in no monomial of $f_l$. Thus $f_l\in S^{(j)}$ for $l\le j$. In particular $J_j=H_j S$ for $H_j:=(f_1,\ldots,f_j)S^{(j)}$. We have
\begin{equation}\label{rad}
 \sqrt{J_j}=\sqrt{(f_1,\ldots,f_j)S^{(j)}}\,S .
\end{equation}
Indeed, the quotient
$S/(\sqrt{H_j}S)\cong (S^{(j)}/\sqrt{H_j})[x_i:i\notin L_j]$
is reduced. This proves $\sqrt{J_j}\subseteq\sqrt{H_j}S$, and $\sqrt{H_j}\subseteq\sqrt{J_j}$ gives the other inclusion. The radical of a homogeneous ideal is homogeneous. To see this, for $u^a$ in the ideal, the $a$th power of the highest weight component of $u$ lies in it. Subtract this component from $u$ in the radical and apply induction on the number of components. For $1\le j<n$ choose a finite homogeneous generating set $\G_j$ of $\sqrt{H_j}$ in $S^{(j)}$. At the two endpoints define
\begin{equation}\label{ends}
             \G_0:=\varnothing,\qquad \G_n:=\{x_1,\ldots,x_n\}.
\end{equation}
These choices satisfy
\begin{equation}\label{Gdef}
          (\G_j)S=\sqrt{J_j},\qquad \G_j\subset S^{(j)}
          \quad(0\le j\le n).
\end{equation}
Indeed, the empty set generates $(0)=\sqrt{J_0}$, and $\sqrt I=(x_1,\ldots,x_n)$ by the argument at the beginning of the proof of Lemma~\ref{free}. If $w_i>d_n$, then setting the other variables to zero would give a surjection $A\to k[x_i]$, which is impossible. Thus $L_n=\{1,\ldots,n\}$.

For the rest of this subsection fix $j$ with $0\le j<n$. We study the passage from $B_j$ to $B_{j+1}=B_j/(f_{j+1})$. To keep the notation short, put
\[
 h=f_{j+1},\quad t=t_{j+1},\quad \mathbf t'=(t_{j+2},\ldots,t_n),\quad
 P=P_j=k[t,\mathbf t'],\quad F_0=k(\mathbf t'),\quad F=F_0(t).
\]
An empty tuple gives $F_0=k$ and an empty sum is zero. Define
\begin{equation}\label{basechange}
 \cO=P_{(t)}=F_0[t]_{(t)},\qquad
 R=B_j\otimes_P\cO,\qquad T=B_j\otimes_P F .
\end{equation}
Here $\cO$ is a discrete valuation ring with uniformizer $t$ and residue field $F_0$. The image of $t$ in $B_j$ is $h+J_j$. Choose a $P$-basis $e_1,\ldots,e_\ell$ of $B_j$ as in Lemma~\ref{free}. In the induced bases the two localization maps are
\begin{equation}\label{injections}
 \begin{aligned}
 B_j\simeq P^\ell &\longrightarrow R\simeq\cO^\ell,
       & (a_i)_{i=1}^\ell&\longmapsto (a_i/1)_{i=1}^\ell,\\
 R\simeq\cO^\ell &\longrightarrow T\simeq F^\ell,
       & (b_i)_{i=1}^\ell&\longmapsto (b_i/1)_{i=1}^\ell .
 \end{aligned}
\end{equation}
Both maps are injective because $P\subset\cO\subset F$. Thus $R$ is free of rank $\ell$ over $\cO$, $T=R[1/h]$ and $\dim_F T=\ell$. Reduction modulo $h$ of the first map also gives an injection, since
\begin{equation}\label{hinject}
 B_j/hB_j=\bigoplus_i k[\mathbf t']\,e_i
      \ \hookrightarrow\ R/hR=\bigoplus_i F_0 e_i .
\end{equation}
Here $e_i$ on each side denotes its residue class. In these coordinates the kernel is the direct sum of $\ell$ copies of $\ker(k[\mathbf t']\to F_0)=0$. Consequently
\begin{equation}\label{intersection}
                         B_j\cap hR=hB_j\qquad \text{inside } R.
\end{equation}

For $y\in T$, let $\bar y$ be its image in $T_{\red}$. For $g\in S$, let $\bar g$ denote its image under the composite $S\to B_j\to T\to T_{\red}$. We write
\[
       \overline{\nabla g}
       =\bigl(\overline{\partial_1g},\ldots,\overline{\partial_ng}\bigr)
       \in T_{\red}^{\,n}.
\]
Here each partial derivative is taken in $S$ before its image in $T_{\red}$ is formed. For example, if $j\ge1$ and $f_1=x_1$, then $\bar f_1=0$ while $\overline{\nabla f_1}=(1,0,\ldots,0)$.

The finite-dimensional $F$-algebra $T$ is Artinian. Denote its maximal ideals by $\mm_1,\ldots,\mm_{m_j}$ and its residue fields by $K_\nu=T/\mm_\nu$. The nilradical of $T$ is the intersection of these maximal ideals, so the Chinese remainder theorem gives
\begin{equation}\label{prod}
 T_{\red}=\prod_{\nu=1}^{m_j}K_\nu,\qquad
 \sum_{\nu=1}^{m_j}[K_\nu:F]=\dim_F T_{\red}\le\ell .
\end{equation}
For each $\nu$ let $\cN_\nu$ be the integral closure of $\cO$ in $K_\nu$ and set $\cN=\prod_\nu\cN_\nu$. The image of $R$ in $T_{\red}$ lies in $\cN$, since $R$ is finite over $\cO$.

Since $\cO=F_0[t]_{(t)}$, Lemma~\ref{dvr} applies to each $\cN_\nu$ before we know whether $K_\nu/F$ is separable. For each maximal ideal $\nn$ of $\cN_\nu$ we obtain a discrete valuation ring, called a branch above $(t)$, with residue field and ramification index
\[
       V=(\cN_\nu)_\nn,\qquad
       \kappa_V=V/\nn V,\qquad e_V=\ord_V(t_{j+1}).
\]
By \eqref{ef} and \eqref{prod} we have
\begin{equation}\label{bounde}
        e_V [\kappa_V:F_0]\le [K_\nu:F]\le\ell .
\end{equation}

To pass from $B_j$ to $B_{j+1}$, we must control the gradient of each new radical generator $b\in\G_{j+1}$. In Section~\ref{s3} the terms involving $\nabla f_{j+1}$ and $\nabla a$ for $a\in\G_j$ will pair to zero after applying Frobenius. For the remaining terms, positive valuation of their coefficients on every branch will allow us to apply Lemma~\ref{powers}.\leadinto
\begin{proposition}\label{local}
Fix $0\le j<n$. For each field $K_\nu$ in \eqref{prod} and every maximal ideal $\nn$ of $\cN_\nu$, suppose that the branch $V=(\cN_\nu)_\nn$ satisfies
\begin{equation}\label{localhyp}
       \kappa_V/F_0\ \text{is separable}
         \qquad\text{and}\qquad e_V\cdot1_V\in V^\times .
\end{equation}
Here $F_0=k(t_{j+2},\ldots,t_n)$, with $F_0=k$ if $j=n-1$.

Then for every $b\in\G_{j+1}$ there are coefficients $\alpha_b,\lambda_{ba}\in T_{\red}$ and $c_{bl}\in\sqrt{t\cN}$ such that
\begin{equation}\label{redrow}
 \overline{\nabla b}
   =\alpha_b\,\overline{\nabla f_{j+1}}
    +\sum_{a\in\G_j}\lambda_{ba}\,\overline{\nabla a}
    +\sum_{l=j+2}^n c_{bl}\,\overline{\nabla f_l}
        \qquad\text{in }T_{\red}^{\,n}.
\end{equation}
\end{proposition}
\begin{proof}
Fix $b\in\G_{j+1}$ and recall that $h=f_{j+1}$ and $t=t_{j+1}$. For each $\nu$, choose one maximal ideal of $\cN_\nu$. By \eqref{localhyp} and Lemma~\ref{generic}, $K_\nu$ is separable over $F=k(t_{j+1},\ldots,t_n)$. We will use \eqref{localhyp} at every branch to estimate the coefficients below. The images of $h,f_{j+2},\ldots,f_n$ in $K_\nu$ are $t,t_{j+2},\ldots,t_n$. By Lemma~\ref{diff} there exist unique $\alpha_b,c_{bl}\in T_{\red}$ such that
\begin{equation}\label{fieldexp}
       \dd\bar b=\alpha_b\,\dd t+
                     \sum_{l=j+2}^n c_{bl}\,\dd t_l
       \quad\text{in }\ \prod_{\nu=1}^{m_j}\Omega_{K_\nu/k}.
\end{equation}
Fix $\nu$ and a maximal ideal $\nn$ of $\cN_\nu$. In $V=(\cN_\nu)_\nn$ choose a uniformizer $\pi$. In calculations in $V$ and $K_\nu$ we take the $\nu$th component in \eqref{prod}.

We claim that
\begin{equation}\label{localbasis}
        \Omega_{V/k}= V\,\dd\pi\ \oplus\
                           \bigoplus_{l=j+2}^n V\,\dd t_l .
\end{equation}
The ring $V$ is a localization of a finitely generated $k$-algebra since $\cO$ is such a localization and $\cN_\nu$ is finite over $\cO$. Hence $\Omega_{V/k}$ is finite over $V$. By \eqref{localhyp}, $\kappa_V/F_0$ is separable. Lemma~\ref{diff} gives
\[
 \pi V/\pi^2 V\longrightarrow
   \Omega_{V/k}/\pi\Omega_{V/k}\longrightarrow
   \Omega_{\kappa_V/k}=\bigoplus_{l=j+2}^n\kappa_V\,\dd t_l
       \longrightarrow0.
\]
The first map sends $\pi+\pi^2V$ to the class of $\dd\pi$. Thus the quotient of $\Omega_{V/k}$ by the span of the $n-j$ displayed differentials is a finite $V$-module $M$ with $M=\pi M$, hence $M=0$ by Nakayama's lemma. By Lemma~\ref{diff},
\[
 K_\nu\otimes_V\Omega_{V/k}\simeq\Omega_{K_\nu/k}
        =\bigoplus_{l=j+1}^n K_\nu\,\dd t_l .
\] The kernel of the resulting surjection $V^{n-j}\to\Omega_{V/k}$ therefore localizes to zero over $K_\nu$. As $V^{n-j}$ is torsion-free, the kernel is zero.

Since $b\in\sqrt{J_{j+1}}$, some integer $N_b\ge1$ satisfies $b^{N_b}\in J_j+(h)$. The image of $b^{N_b}$ in $V$ lies in $tV\subseteq\pi V$. Since $\pi V$ is prime, the image of $b$ belongs to $\pi V$. Write $t=\pi^e v$ and $b=\pi w$ in $V$, with $e\ge1$, $v\in V^\times$ and $w\in V$. For $y\in V$ denote by $D_\pi y,D_l y$ the coefficients of $\dd y$ in \eqref{localbasis}. Direct differentiation gives
\begin{align}
 D_\pi t&=\pi^{e-1}(ev+\pi D_\pi v),&
 D_l t&=\pi^e D_l v, \label{v1}\\
 D_\pi b&=w+\pi D_\pi w,&
 D_l b&=\pi D_l w .\label{v2}
\end{align}
Since $e=e_V$ is a unit in $V$, the factor $ev+\pi D_\pi v$ is a unit. Thus $\operatorname{ord}_V(D_\pi t)=e-1$ and $D_l t\in\pi^e V$. Comparing coefficients in \eqref{fieldexp} gives
\begin{equation}\label{valcoef}
 \alpha_b=\frac{D_\pi b}{D_\pi t}\in\pi^{1-e}V,\qquad
 c_{bl}=D_l b-\alpha_bD_l t\in\pi V .
\end{equation}
This holds for every $\nu$ and every $\nn$. Since $\cN_\nu=\bigcap_{\nn}(\cN_\nu)_\nn$ inside $K_\nu$, with $\nn$ ranging over the maximal ideals, $c_{bl}\in\cN$. All primes containing $t$ in $\cN$ are maximal since $\cN/t\cN$ is finite over $F_0$. By \eqref{valcoef}, the $\nu$th component of $c_{bl}$ belongs to $\nn V\cap\cN_\nu=\nn$ for every $\nn$. Hence
\begin{equation}\label{powerN}
                     c_{bl}\in\sqrt{t\cN}.
\end{equation}

We now relate the differentials in \eqref{fieldexp} to gradients in $S$. Set $H=\sqrt{J_j}$ and write $B_{j,\red}=S/H$ for the reduction of $B_j$. Under the identification $\Omega_{S/k}=\bigoplus_i S\,\dd x_i$, the conormal sequence \eqref{conormal} for $S\twoheadrightarrow B_{j,\red}$ becomes the following exact sequence of $B_{j,\red}$-modules.
\begin{equation}\label{conS}
 H/H^2\xrightarrow{\ \delta\ }B_{j,\red}^{\,n}\xrightarrow{\ \psi\ }\Omega_{B_{j,\red}/k}
       \longrightarrow0 ,
\end{equation}
where
\[
 \delta(g+H^2)=(\partial_i g+H)_{i=1}^n,\qquad
 \psi((z_i)_i)=\sum_{i=1}^n z_i\,\dd(x_i+H).
\]
The first formula is independent of the representative of $g+H^2$, since $\partial_i(H^2)\subseteq H$. The second map sends the image of $g+H^2$ under $\delta$ to $\dd(g+H)=0$.

Let $W$ be the image of $P\setminus\{0\}$ under $P\hookrightarrow B_j\twoheadrightarrow B_{j,\red}$. A nonzero element of $P$ cannot become nilpotent in $B_j$, since $P$ is a domain and the first map is injective. Thus $0\notin W$. Localizing $B_j$ at $P\setminus\{0\}$ gives $T=B_j\otimes_P F$. The nilradical commutes with localization, so
\[
  W^{-1}B_{j,\red}\cong (B_{j,\red}\otimes_P F)
     \cong (B_j\otimes_P F)_{\red}=T_{\red}.
\]
Indeed, if a fraction $y/s$ is nilpotent, then $v y^a=0$ for some $v\in P\setminus\{0\}$ and $a\ge1$, so $vy$ is nilpotent and $y/s=(vy)/(vs)$.

Apply the exact localization functor $W^{-1}(-)$ to \eqref{conS}. For each $B_{j,\red}$-module $M$ we have $W^{-1}M\cong M\otimes_{B_{j,\red}} T_{\red}$. Hence $B_{j,\red}^{\,n}$ becomes $T_{\red}^{\,n}$, and Lemma~\ref{diff} identifies $W^{-1}\Omega_{B_{j,\red}/k}$ with $\Omega_{T_{\red}/k}$. The resulting sequence is
\begin{equation}\label{conT}
 (H/H^2)\otimes_{B_{j,\red}} T_{\red}
    \xrightarrow{\ \delta_T\ }T_{\red}^{\,n}
    \xrightarrow{\ \psi_T\ }\Omega_{T_{\red}/k}
       \longrightarrow0 .
\end{equation}
For $g\in H$, $c\in T_{\red}$ and $z_i\in T_{\red}$ the two maps are given by
\[
 \delta_T((g+H^2)\otimes c)=c\,\overline{\nabla g},
 \qquad \psi_T((z_i)_i)=\sum_i z_i\,\dd\bar x_i .
\]
Since $\G_j$ generates $H$ by \eqref{Gdef}, the classes $a+H^2$ for $a\in\G_j$ generate $H/H^2$ over $B_{j,\red}$. Exactness at $T_{\red}^{\,n}$ now gives
\begin{equation}\label{span}
 \ker\psi_T=\im\delta_T
          =\sum_{a\in\G_j} T_{\red}\,\overline{\nabla a}.
\end{equation}
For each idempotent $e$ in the product \eqref{prod}, differentiating $e^2=e$ gives $(1-2e)\dd e=0$. Since $(1-2e)^2=1$, we have $\dd e=0$. Thus differentiation respects the decomposition into factors and $\Omega_{T_{\red}/k}\cong\prod_{\nu=1}^{m_j}\Omega_{K_\nu/k}$. For every $g\in S$, the product rule gives $\psi_T(\overline{\nabla g})=\dd\bar g$. In particular, $\psi_T$ sends $\overline{\nabla h}$ to $\dd t$ and $\overline{\nabla f_l}$ to $\dd t_l$ for $l>j+1$. Equation~\eqref{fieldexp} therefore gives
\[
 \overline{\nabla b}-\alpha_b\,\overline{\nabla h}
      -\sum_{l=j+2}^n c_{bl}\,\overline{\nabla f_l}\in\ker\psi_T .
\]
Equations \eqref{span} and \eqref{powerN} prove \eqref{redrow}.
\end{proof}

In characteristic zero the hypotheses in \eqref{localhyp} hold for every $j$, since finite extensions are separable and every positive integer is invertible in $k$. In characteristic $p>0$ the condition on $e_V$ is equivalent to $p\nmid e_V$.

\subsection{Successive division}\label{s2}
Let $k$ be a field of characteristic $p>0$. For $0\le j\le n$, let $\Fam_j$ be a finite subset of $S^{(j)}=k[x_i:i\in L_j]$, with
\[
       \Fam_0=\varnothing,\qquad \Fam_n=\{x_1,\ldots,x_n\}.
\]
We will use $\Fam_j=\G_j$ in the proof of Theorem~\ref{tame} and the specialized sets in Appendix~\ref{second}. For this reason we impose no condition on the ideals generated by the intermediate sets $\Fam_j$.

For $0\le j<n$, a power $q$ of $p$ and a column $U=(U_1,\ldots,U_n)^{\mathsf T}\in B_j^n$, recall from \eqref{pair} that $[g,U]_q=\sum_i(\partial_i g)^q U_i$ in $B_j$. If $U^\prime$ is the image of $U$ in $B_{j+1}^n$, then $[b,U^\prime]_q=0$ in $B_{j+1}$ precisely when $[b,U]_q$ belongs to $f_{j+1}B_j$.

A nonzero column arising from a derivation may vanish when reduced modulo $f_{j+1}$. We first divide out the largest common power of $f_{j+1}$ and then reduce. The implication below ensures that the resulting column satisfies the equations for $\Fam_{j+1}$. Only the entries indexed by $L_{j+1}$ occur in the pairings with $f_{j+1}$ and with elements of $\Fam_j\cup\Fam_{j+1}$. These entries have unique lifts in the degrees needed below, even when the full column does not (see \eqref{low}--\eqref{partiallift}). At the last step the coordinate equations force every entry to vanish.\leadinto
\begin{proposition}\label{division}
Suppose there is a single power $q=p^u$, $u\ge1$, for which the following condition holds for every $0\le j<n$. If a column $U\in B_j^n$ satisfies
\[
    [f_{j+1},U]_q=0,\qquad [a,U]_q=0\quad(a\in\Fam_j)
       \qquad\text{in } B_j,
\]
then
\begin{equation}\label{transfer}
    [b,U]_q\in f_{j+1}B_j\qquad\text{for every }b\in\Fam_{j+1}.
\end{equation}
Under this hypothesis, $\Der_k(A)_{-s}=0$ for every positive integer $s$.
\end{proposition}
\begin{proof}
Fix such a $q$ and suppose $0\ne D\in\Der_k(A)_{-s}$ for some $s>0$. Choose $Y_i\in S_{w_i-s}$ such that $D(x_i+I)=Y_i+I$. For some $i_0$, $Y_{i_0}\notin I$. By the Leibniz rule,
\begin{equation}\label{rels}
                \sum_i(\partial_i f_l)Y_i\in I\qquad(1\le l\le n).
\end{equation}
For $0\le j\le n$ define graded rings and quotient maps
\begin{equation}\label{chain3}
 C_j=S/(J_j,f_{j+1}^{\,q},\ldots,f_n^{\,q}),\qquad
 \varphi_j\colon B_j\longrightarrow C_j .
\end{equation}
For $j=n$ the list of $q$th powers is empty, so $\varphi_n$ is the identity. For $j<n$ and $h=f_{j+1}$ one has $C_{j+1}=C_j/h C_j$. Since $\ker\varphi_j$ is generated in degrees at least $qd_{j+1}$,
\begin{equation}\label{low}
 (\varphi_j)_a\colon(B_j)_a\xrightarrow{\ \cong\ }(C_j)_a
          \qquad(a<qd_{j+1}),
\end{equation}
where $(\varphi_j)_a$ denotes the restriction to degree $a$.

For an integer $\rho>0$ define the space of columns
$\mathcal V_{j,\rho}=\prod_{i=1}^n(C_j)_{qw_i-\rho}$.
For $V\in\mathcal V_{j,\rho}$ define $\mathcal L_{j,\rho}(V)\in B_j^n$ by $\mathcal L_{n,\rho}(V)=V$ and, for $j<n$, by
\begin{equation}\label{lift}
  \bigl(\mathcal L_{j,\rho}(V)\bigr)_i=
  \begin{cases}
   (\varphi_j)_{qw_i-\rho}^{-1}(V_i), & i\in L_{j+1},\\
   0, & i\notin L_{j+1}.
  \end{cases}
\end{equation}
The inverse in \eqref{lift} exists by \eqref{low} since $qw_i-\rho<qd_{j+1}$ for $i\in L_{j+1}$. The map $\mathcal L_{j,\rho}$ need not lift the entire column. For $g\in\{f_{j+1}\}\cup\Fam_j\cup\Fam_{j+1}$ one has $\partial_i g=0$ if $i\notin L_{j+1}$. Thus, for every such $g$,
\begin{equation}\label{partiallift}
 \varphi_j\bigl([g,\mathcal L_{j,\rho}(V)]_q\bigr)
    =\sum_{i\in L_{j+1}}(\partial_i g)^q V_i=[g,V]_q .
\end{equation}
The restriction on the indices in \eqref{lift} is essential. For instance, take $S=k[x,y]$ with weights $(1,3)$, equations $(x^2,y^2)$, $j=0$ and $\rho=q$. The $y$-entry has degree $2q=qd_1$. The zero class in $(C_0)_{2q}$ has two distinct lifts $0$ and $x^{2q}$ in $(B_0)_{2q}$. This entry does not occur in the pairings in \eqref{partiallift}, since $L_1$ contains only the index of $x$. In general the restriction is on the indices of the entries to be lifted. Their polynomial representatives may involve variables of higher weight.

For each $j$ we shall construct $\rho>0$ and $0\ne V\in\mathcal V_{j,\rho}$ such that
\begin{align}
 [f_l,V]_q&=0\quad\text{in } C_j
                  &&(1\le l\le n),\label{ind1}\\
 [a,\mathcal L_{j,\rho}(V)]_q&=0\quad\text{in }B_j
                  &&(a\in\Fam_j).\label{ind2}
\end{align}
The two identities have different roles. We divide the column in $C_j$ using \eqref{ind1}. The exact equalities \eqref{ind2} in $B_j$ allow us to apply \eqref{transfer} after division.

\medskip\noindent
\emph{The case $j=0$.}
Take $\rho=qs$ and $V_i=Y_i^{\,q}+(f_1^{\,q},\ldots,f_n^{\,q})$ in $C_0$. Since $q(w_i-s)=qw_i-\rho$, one has $V\in\mathcal V_{0,\rho}$. The $q$th powers of \eqref{rels} give \eqref{ind1}. Condition \eqref{ind2} is empty since $\Fam_0=\varnothing$.

For a ring $R$ of characteristic $p$ put $R_{[q]}:=\{a^q:a\in R\}$. Choose a $k_{[q]}$-basis $\mathcal B$ of $k$ containing $1$. Splitting each monomial exponent into its quotient and remainder modulo $q$ gives
\begin{equation}\label{pbase}
 S_{[q]}=k_{[q]}[x_1^q,\ldots,x_n^q],\qquad
 S=\bigoplus_{\substack{\beta\in\mathcal B\\0\le\alpha_i<q}}
            S_{[q]}\,\beta x^\alpha .
\end{equation}
If $V_{i_0}=0$, write $Y_{i_0}^{\,q}=\sum_l Z_l f_l^{\,q}$ for $Z_l\in S$. The $S_{[q]}$-linear projection in \eqref{pbase} onto the summand indexed by $(\beta,\alpha)=(1,0)$ gives
$Y_{i_0}^{\,q}=\sum_l Q_l^q f_l^{\,q}$ for some $Q_l\in S$. Since $S$ is a domain, $(Y_{i_0}-\sum_l Q_l f_l)^q=0$ implies $Y_{i_0}\in J_n$, contradicting the choice of $i_0$. Thus $V\ne0$.

\medskip\noindent
\emph{The passage from $j$ to $j+1$.}
Suppose $j<n$ and $0\ne V\in\mathcal V_{j,\rho}$ satisfies \eqref{ind1}--\eqref{ind2}. Set $h=f_{j+1}$ and
\begin{equation}\label{nu}
 \nu=\max\{m\in\Z_{\ge0}:V\in h^{\,m} C_j^n\},\qquad
 \rho'=\rho+\nu d_{j+1}.
\end{equation}
Since $h^q=0$ in $C_j$, one has $0\le\nu<q$. Choose $W\in\mathcal V_{j,\rho'}$ with $V=h^\nu W$. Indeed, in any preimage of $V_i$ under multiplication by $h^\nu$, its homogeneous component of degree $qw_i-\rho'$ still maps to $V_i$. If $V_i\ne0$, this component is nonzero and in particular $qw_i-\rho'\ge0$. If $V_i=0$, take $W_i=0$. Define
\begin{equation}\label{vprime}
                  V'=W\bmod h\in\mathcal V_{j+1,\rho'} .
\end{equation}
If $V'=0$, then $W\in h C_j^n$, contradicting \eqref{nu}. Hence $V'\ne0$.

\smallskip\noindent
\emph{Annihilators in $C_j$.}
To prove \eqref{ind1} for $V'$, put $R_j'=B_j/(f_{j+2}^{\,q},\ldots,f_n^{\,q})$. Since $B_j$ is free over $P_j$, the module $R_j'$ is free over
\[
 k[t_{j+1},\ldots,t_n]/(t_{j+2}^q,\ldots,t_n^q).
\]
This ring is a polynomial ring in $t_{j+1}$ over $k[t_{j+2},\ldots,t_n]/(t_{j+2}^q,\ldots,t_n^q)$. Thus $h$ is a nonzerodivisor on $R_j'$. In $C_j=R_j'/(h^q)$ it follows that
\begin{equation}\label{ann}
 \Ann_{C_j}(h^\nu):=\{c\in C_j:h^\nu c=0\}
      =h^{q-\nu}C_j\subseteq h C_j .
\end{equation}
Indeed, $h^\nu y=h^q z$ in $R_j'$ implies $y=h^{q-\nu}z$, and the reverse inclusion in \eqref{ann} follows from $h^q=0$ in $C_j$. This includes $\nu=0$, when the annihilator is zero. By \eqref{ind1} and \eqref{ann},
\[
 h^\nu[f_l,W]_q=[f_l,V]_q=0
 \quad\Longrightarrow\quad [f_l,W]_q\in h C_j
 \quad\Longrightarrow\quad [f_l,V']_q=0\ \text{in }C_{j+1}.
\]

\smallskip\noindent
\emph{Cancellation in $B_j$.}
For \eqref{ind2} put $\wt V=\mathcal L_{j,\rho}(V)$ and $\wt W=\mathcal L_{j,\rho'}(W)$. For $i\in L_{j+1}$ we have
\[
 \wt V_i-h^\nu\wt W_i\in
       (\ker\varphi_j)_{qw_i-\rho}=0.
\]
Both entries in \eqref{lift} are zero for $i\notin L_{j+1}$. Therefore $\wt V=h^\nu\wt W$ in $B_j^n$. By \eqref{partiallift} and \eqref{ind1},
\begin{align}
 \varphi_j([h,\wt V]_q)&=[h,V]_q=0,\notag\\
 [h,\wt V]_q&\in(\ker\varphi_j)_{qd_{j+1}-\rho}=0.
                                                   \label{liftedrow}
\end{align}
Here every nonzero summand of $[h,\wt V]_q$ has degree
$q(d_{j+1}-w_i)+qw_i-\rho=qd_{j+1}-\rho$. The equalities $[a,\wt V]_q=0$ for $a\in\Fam_j$ hold in $B_j$ by \eqref{ind2}, without any bound on the degrees of the generators. In $B_j$ the element $h$ is a nonzerodivisor by Lemma~\ref{free}. Thus the equalities $0=[g,\wt V]_q=h^\nu[g,\wt W]_q$ for $g=h$ and $g\in\Fam_j$ give
\begin{equation}\label{exact}
       [h,\wt W]_q=0,\qquad [a,\wt W]_q=0\quad(a\in\Fam_j)
                   \quad\text{in }B_j .
\end{equation}
The equalities in \eqref{exact} are precisely the hypotheses on the column $U=\wt W$ in the proposition. Applying \eqref{transfer} gives
\begin{equation}\label{lastb}
      [b,\wt W]_q\in h B_j\qquad (b\in\Fam_{j+1}).
\end{equation}
Let $\tau_j\colon B_j\to B_{j+1}$ be the quotient map. For each $i\in L_{j+1}$,
\[
 \varphi_{j+1}\big(\tau_j(\wt W_i)\big)=V'_i,\qquad
 \tau_j(\wt W_i)\in(B_{j+1})_{qw_i-\rho'} .
\]
If $j+1<n$, then $qw_i-\rho'<qd_{j+1}\le qd_{j+2}$, so \eqref{low} at $j+1$ gives $\tau_j(\wt W_i)=\mathcal L_{j+1,\rho'}(V')_i$. For $j+1=n$ this follows from $\varphi_n=\mathrm{id}$. Every $b\in\Fam_{j+1}$ belongs to $k[x_i:i\in L_{j+1}]$, whence
\[
 [b,\mathcal L_{j+1,\rho'}(V')]_q
     =\tau_j([b,\wt W]_q)=0
\]
by \eqref{lastb}. This proves \eqref{ind2} at $j+1$.

\medskip\noindent
\emph{The case $j=n$.}
The induction gives $0\ne V\in C_n^n$. But $\Fam_n=\{x_1,\ldots,x_n\}$, $C_n=B_n$ and $\mathcal L_{n,\rho}(V)=V$. By \eqref{ind2},
\[
             V_i=[x_i,V]_q=0\qquad(1\le i\le n).
\]
This contradiction proves the proposition.
\end{proof}

The proof uses \eqref{transfer} only for the column $\wt W$ in \eqref{exact}. Thus it would suffice at stage $j$ to test columns $U$ for which, for some integer $\rho'>0$,
\begin{equation}\label{testdegrees}
 U_i\in(B_j)_{qw_i-\rho'}\quad(i\in L_{j+1}),\qquad
 U_i=0\quad(i\notin L_{j+1}).
\end{equation}
The argument with differentials gives \eqref{transfer} for all columns. Example~\ref{leastpower} shows that restricting the degrees as in \eqref{testdegrees} can change the least admissible power.

\subsection{Ramification and the proof of Main Theorem B}\label{s3}
For each $0\le j<n$, use the fields and valuation rings constructed in Section~\ref{s1} from $B_j$ and $P_j$. We keep the same ordering of $f_1,\ldots,f_n$ throughout.

We now use a common power of Frobenius to turn the gradient identities of Proposition~\ref{local} into the divisibilities required by Proposition~\ref{division}. This gives a criterion for vanishing that also applies to some algebras with $p\le\ell$. Main Theorem~B will follow by applying \eqref{bounde} to each branch.\leadinto
\begin{theorem}\label{tame}
Suppose $\operatorname{char}k=p>0$. Assume that the equations can be ordered with $d_1\le\cdots\le d_n$ so that, for each $0\le j<n$ and every branch $V$ above $(t_{j+1})$ in every field $K_\nu$ of \eqref{prod}, the extension $\kappa_V/k(t_{j+2},\ldots,t_n)$ is separable and $p\nmid e_V$. Then
\[
                    \Der_k(A)_{-s}=0\qquad(s\in\Z_{>0}).
\]
\end{theorem}

\begin{proof}
We verify \eqref{transfer} for $\Fam_j=\G_j$ with a single power $q$ of $p$. For each $0\le j<n$ use the rings in \eqref{basechange}, identifying the image of $t$ in $R$ with $h$. By \eqref{injections}, $R$ is free of rank $\ell$ over $\cO$ and $T=R[1/t]$. The algebra $\cN=\prod_\nu\cN_\nu$ is finite over $\cO$ by Lemma~\ref{dvr} and contains $R_{\red}$. Choose $M_j\ge0$ as in Lemma~\ref{powers} so that $t^{M_j}\cN\subseteq R_{\red}$.

The integers $M_j$ depend on the inclusions $R_{\red}\subseteq\cN$ at the successive stages. Choose integers $m\ge0$ and $r\ge1$ and set $q$ so that
\begin{equation}\label{uniform}
 p^m\ge\ell\bigl(1+\max_{0\le j<n} M_j\bigr),\qquad
 p^r\ge\ell,\qquad q=p^{m+r}.
\end{equation}
Fix $j<n$. The hypotheses of the theorem give \eqref{localhyp}, so Proposition~\ref{local} gives the row identity \eqref{redrow}. For each coefficient $c_{bl}$ with $l>j+1$, we have $c_{bl}\in\sqrt{t\cN}$. Lemma~\ref{powers}(ii) and \eqref{uniform} give a homomorphism $\Phi_q\colon T_{\red}\to T$ with $\Phi_q(c_{bl})\in hR$. No $k$-linearity of $\Phi_q$ is required.

Let $U\in B_j^n$ satisfy $[h,U]_q=0$ and $[a,U]_q=0$ for all $a\in\G_j$ in $B_j$. Fix $b\in\G_{j+1}$. Apply $\Phi_q$ entrywise to the row identity \eqref{redrow} and multiply the resulting row by the original column $U$ in $T$. Since $\Phi_q(\overline{\partial_i g})=(\partial_i g)^q$, we obtain
\begin{align}
 [b,U]_q&=\Phi_q(\alpha_b)[h,U]_q+
       \sum_{a\in\G_j}\Phi_q(\lambda_{ba})[a,U]_q+
       \sum_{l=j+2}^n\Phi_q(c_{bl})[f_l,U]_q \notag\\
   &=\sum_{l=j+2}^n\Phi_q(c_{bl})[f_l,U]_q\in hR .
                                                        \label{contractB}
\end{align}
Indeed $[f_l,U]_q\in B_j\subseteq R$ and the coefficients in the last sum belong to $hR$ by \eqref{cpowerlift}. Since $[b,U]_q$ belongs to $B_j$, \eqref{intersection} yields
\[
                       [b,U]_q\in B_j\cap hR=hB_j .
\]
This proves \eqref{transfer} simultaneously for all $j$. Proposition~\ref{division} gives the assertion.
\end{proof}

\begin{proof}[Proof of Main Theorem B]
For every $j$, every $\nu$ and every branch $V$ in $K_\nu$, \eqref{bounde} gives
\[
              e_V[\kappa_V:F_0]\le [K_\nu:F]\le\ell<p .
\]
Thus $1\le e_V<p$. The inseparable degree of $\kappa_V/F_0$ is a power of $p$ dividing $[\kappa_V:F_0]<p$, so it equals one. Theorem~\ref{tame} now applies.
\end{proof}

\subsection{Proof of Main Theorem A by reduction modulo primes}\label{s4}
It remains to see why a counterexample in characteristic zero would persist in a characteristic to which Main Theorem~B applies. The key point is that the dimension $\ell$ is unchanged by the specializations in Lemma~\ref{descent}.\leadinto
\begin{proof}[Proof of Main Theorem A]
Let $k$ be a field of characteristic zero and let $A=S/I$ be as in \eqref{mainsetup}. Suppose that $A$ admits a nonzero $k$-derivation $D$ of weight $-s$, with $s>0$. Choose homogeneous representatives of the values $D(x_i+I)$ and take the finitely generated subalgebra $\Lambda\subseteq k$ given by Lemma~\ref{descent}. Apply Lemma~\ref{specialize} with $a=1$ and $N=\ell$. For the resulting homomorphism $\sigma\colon\Lambda\to\kappa$ to a finite field, Lemma~\ref{descent} gives
\begin{equation}\label{reduceA}
       p=\operatorname{char}\kappa>\ell=\dim_\kappa A^\sigma,\qquad
       0\ne D^\sigma\in\Der_\kappa(A^\sigma)_{-s}.
\end{equation}
This contradicts Main Theorem~B.
\end{proof}

\appendix
\newtheorem*{conjecture}{Halperin's conjecture (1976)}
\section{The Halperin Conjecture and Main Theorem A}\label{topapp}
\subsection{The conjecture and Meier's criterion}\label{Aone}
Let $G$ be a compact connected Lie group and $H$ a closed connected subgroup containing a maximal torus of $G$. A motivating example is the fibration
\begin{equation}\label{borel}
                    G/H\longrightarrow BH\longrightarrow BG
\end{equation}
where $BG$ and $BH$ are the classifying spaces of the two groups. Borel \cite[Section~26, pp.~188--191]{Borel} uses the polynomial description of $H^*(BG;\mathbb R)$ on even-degree generators in the proof of Proposition~26.1 (p.~190) and proves $H^{\rm odd}(G/H;\mathbb R)=0$ in the proof of Theorem~26.1(b) (p.~191). The real Serre spectral sequence of \eqref{borel} therefore collapses at $E_2$ by parity (see \cite[Theorem~22.2, pp.~180--181]{Borel}). Both $G/H$ and $BG$ have finite-dimensional rational cohomology in each degree, and $BG$ is simply connected. Hence change of coefficients identifies the real $E_2$-page with the scalar extension of the rational one. Exactness of $-\otimes_\Q\mathbb R$ and induction give
\[
 E_r(\mathbb R)\cong E_r(\Q)\otimes_\Q\mathbb R,\qquad
 d_r(\mathbb R)=d_r(\Q)\otimes 1\qquad (r\ge2).
\]
Faithfulness gives $d_r(\Q)=0$ for $r\ge2$ (see also \cite[p.~329]{Meier}). In 1976 Halperin conjectured that hypotheses on the fibre alone would suffice for collapse over a simply connected base \cite[Section~39, Problem~1, p.~516]{FHT}.

We use the conventions on topological spaces in \cite[Section~0, p.~1]{FHT} and assume all spaces to be path-connected. We write $H^q(Y)=H^q(Y;\Q)$ for rational singular cohomology and $\pi_q(Y)$ for the $q$th homotopy group. Put $H^*(Y)=\bigoplus_{q\ge0}H^q(Y)$ with the cup product. A simply connected space $X$ is \emph{rationally elliptic} if
\begin{equation}\label{ell}
  \sum_{q\ge0}\dim_{\Q} H^q(X)<\infty,\qquad
  \sum_{q\ge2}\dim_{\Q}\bigl(\pi_q(X)\otimes_{\Z}\Q\bigr)<\infty .
\end{equation}
For such $X$ we distinguish the two integers
\begin{equation}\label{chi}
\begin{aligned}
 \chi(X)&=\sum_{q\ge0}(-1)^q\dim_{\Q} H^q(X),\\
 \chi_\pi(X)&=\sum_{q\ge2}(-1)^q\dim_{\Q}\bigl(\pi_q(X)\otimes_{\Z}\Q\bigr).
\end{aligned}
\end{equation}
We call $X$ \emph{positively elliptic} if it is rationally elliptic and $\chi(X)>0$.

For the homogeneous spaces above, the parity of the cohomology of both the base and the fibre forces collapse. The conjecture dispenses with the parity assumption on the base. We recall the formulation proved in the introduction. Theorem~\ref{equiv} below shows that this statement also implies Main Theorem~A.\leadinto
\begin{conjecture}
Let $X\xrightarrow{\iota}E\to B$ be a Serre fibration of simply connected spaces. If $X$ is rationally elliptic and $\chi(X)\ne0$, the rational cohomology Serre spectral sequence
\begin{equation}\label{ss}
 E_2^{a,b}=H^a(B)\otimes_{\Q}H^b(X)\quad\Longrightarrow\quad H^{a+b}(E)
\end{equation}
collapses at $E_2$. Thus $d_r^{a,b}\colon E_r^{a,b}\to E_r^{a+r,b-r+1}$ vanishes for all $r\ge2$ and $a,b\ge0$.
\end{conjecture}

Thomas \cite[pp.~72--74, Theorems~2 and~3]{Thomas} recorded the conjecture and treated rational fibrations with rationally elliptic fibre $X$ satisfying
\[
   \chi_\pi(X)=0,\qquad
   \sum_{i\ge1}\dim_\Q\bigl(\pi_{2i+1}(X)\otimes_{\Z}\Q\bigr)\le2 .
\]
His Theorem~3 gives purity in this case. By his Theorem~2 the restriction $\iota^*\colon H^*(E)\to H^*(X)$ is then surjective. The direction of this map is explicit in the algebraic formulation and in the characterization by a right inverse \cite[Theorem~$2'$, p.~78, and Section~7, Lemma~1, p.~87]{Thomas}. See also \cite[(2.7), pp.~333--334]{Meier} for the formulation with at most two algebra generators. Thomas states the equivalence with collapse for Serre fibrations under finite type assumptions on the cohomology of the base and fibre. We recall the edge map argument below, which only requires finite-dimensionality of the cohomology of the fibre in each degree.

Meier \cite[(1.2), p.~330]{Meier} calls a fibration \emph{rationally orientable} if the monodromy action of $\pi_1(B)$ on $H^*(X)$ is trivial. This holds in particular for a simply connected base. For rationally orientable fibrations with $X$ as in \eqref{ell}, the description of $E_2$ in \eqref{ss} holds. Meier \cite[(2.1), p.~331, and (2.3), p.~332]{Meier} formulates the conjecture in terms of surjectivity of the restriction to the fibre. Indeed, the edge homomorphism \cite[Chap.~II, Section~9(a), p.~456]{Serre} gives
\[
 \im\bigl(\iota^*\colon H^*(E)\to H^*(X)\bigr)
       =E_\infty^{0,*}\subseteq E_2^{0,*}=H^*(X).
\]
There are no incoming differentials to column zero. If $\iota^*$ is surjective, all classes in this column survive. The first nonzero differential would therefore vanish both on this column and on row zero, hence on the algebra they generate. This proves the equivalence of surjectivity and collapse.

For $s\in\Z_{>0}$, a graded derivation of degree $-s$ on $H^*(X)$ is a $\Q$-linear map $D$ such that for $u\in H^a(X)$ and $v\in H^b(X)$,
\begin{equation}\label{graded}
 D(u)\in H^{a-s}(X),\qquad D(uv)=D(u)v+(-1)^{sa}uD(v).
\end{equation}
Negative cohomology groups are zero. Write $\Der_{\Q}^{<0}H^*(X)$ for the direct sum of these spaces of derivations over $s>0$.

Meier's criterion explains why Main Theorem~A is relevant to the conjecture. It relates collapse for a fixed fibre to derivations of its cohomology algebra. We state the criterion in the homotopy category of pointed connected CW complexes \cite[Section~1]{Meier}.

\medskip\noindent
\textbf{Meier's criterion \cite[Theorem~A]{Meier}.}
\emph{Fix a rationally elliptic space $X$ with $\chi_\pi(X)=0$. The following are equivalent.}
\begin{enumerate}
\renewcommand{\labelenumi}{\textup{(\roman{enumi})}}
\setlength{\itemsep}{1pt}
\item \emph{For every rationally orientable Serre fibration with fibre $X$, the rational Serre spectral sequence collapses at $E_2$.}
\item $\Der_{\Q}^{<0}H^*(X)=0$.
\end{enumerate}
For the algebraic reformulation, see also Kennard and Wu \cite[Example~2.3 and the discussion following it, pp.~3607--3608]{KW}. For rational fibrations of simply connected CW complexes of finite type over $\Q$, Lupton \cite[pp.~115 and~120, Theorem~1.5(1) and~(3)]{Lupton98} states the criterion for a fixed positively elliptic fibre in terms of surjectivity of restriction. We prove (ii) $\Rightarrow$ (i) below without assuming that the base has finite type.

Meier calls a simply connected space satisfying \eqref{ell} a space of type $F$. He proved the conjecture for $G/T$, where $T$ is a maximal torus of $G$, and for certain other flag manifolds \cite[Theorem~(2.8), p.~334, and Theorem~B, p.~336]{Meier}. Shiga and Tezuka \cite[Theorem~A, p.~81]{ST} proved that restriction to the fibre is surjective in rational cohomology for every orientable fibration with fibre $G/H$ as in \eqref{borel}. Kennard and Wu \cite[Theorem, p.~3606]{KW} proved the conjecture for formal dimension $\max\{q:H^q(X)\ne0\}\le20$.

\subsection{Rational cohomology}

To apply Main Theorem~A to $H^*(X)$, we need a complete intersection presentation. The following structure theorem gives this presentation and explains why $\chi(X)\ne0$ and $\chi_\pi(X)=0$ select the same rationally elliptic fibres.\leadinto
\begin{theorem}[{\cite[Proposition~32.16, pp.~447--448]{FHT}}]\label{structure}
If $X$ is rationally elliptic, then $\chi(X)\ge0$ and $\chi_\pi(X)\le0$. The following conditions are equivalent.
\begin{enumerate}
\renewcommand{\labelenumi}{\textup{(\roman{enumi})}}
\setlength{\itemsep}{1pt}
\item $\chi(X)>0$.
\item $\chi_\pi(X)=0$.
\item There is an isomorphism of graded $\Q$-algebras
\begin{equation}\label{cohom}
 H^*(X)\cong\Q[y_1,\ldots,y_m]/(g_1,\ldots,g_m)
\end{equation}
with all $\deg y_i$ positive and even and $g_1,\ldots,g_m$ a homogeneous regular sequence of positive degrees. The case $m=0$ denotes $\Q$.
\end{enumerate}
\end{theorem}

A first nonzero differential in the Serre spectral sequence would give a negative-degree derivation of the cohomology of the fibre. We make this step explicit for the purely even algebras in \eqref{cohom}, following \cite[Lemma~(2.5)(a), pp.~332--333]{Meier}. This will let us apply Main Theorem~A without a finite type assumption on the base.\leadinto
\begin{lemma}\label{meierlemma}
Let $X\xrightarrow{\iota}E\to B$ be a rationally orientable Serre fibration with $X$ simply connected, $\dim_{\Q}H^*(X)<\infty$ and $H^{2i+1}(X)=0$ for all $i\ge0$. If $\Der^{<0}_{\Q}H^*(X)=0$, then $E_2=E_\infty$ and $\iota^*$ is surjective.
\end{lemma}
\begin{proof}
For each $b\ge0$ let $\mathcal H^b$ denote the local coefficient system on $B$ whose stalk at the base point is $H^b(X)$. The cohomological Serre spectral sequence has $E_2^{a,b}=H^a(B;\mathcal H^b)$ \cite[Chap.~II, Proposition~6, p.~454]{Serre}. Rational orientability means that the action of $\pi_1(B)$ on $H^b(X)$ is trivial, so $\mathcal H^b$ is constant. For a $\Q$-vector space $V$, let $C^*(B;V)$ denote singular cochains with constant coefficients in $V$. Consider the cochain map
\[
 C^*(B;\Q)\otimes_\Q H^b(X)\longrightarrow C^*(B;H^b(X)),
 \qquad c\otimes x\longmapsto \bigl(\sigma\mapsto c(\sigma)x\bigr),
\]
where $\sigma$ is a singular simplex of the appropriate dimension. Since $H^b(X)$ is finite-dimensional, a basis $x_1,\ldots,x_d$ identifies any $H^b(X)$-valued cochain uniquely with a sum $\sum_{i=1}^d c_i x_i$ of scalar cochains times basis vectors. The inverse map sends this cochain to $\sum_i c_i\otimes x_i$ and commutes with the coboundary. Tensoring over $\Q$ is exact, so taking cohomology gives
\[
 E_2^{a,b}\cong H^a(B)\otimes_\Q H^b(X).
\]
Under these identifications the product on $E_2$ is the graded tensor product of the cup products on $B$ and $X$ \cite[Chap.~II, Section~8, formula~(5), p.~454, and Section~10(b), Proposition~8, pp.~458--459]{Serre}. For $u\in H^a(B)$, $v\in H^{a'}(B)$, $x\in H^b(X)$ and $y\in H^{b'}(X)$ it is given by
\[
 (u\otimes x)(v\otimes y)=(-1)^{ba'}(u\smile v)\otimes(x\smile y).
\]
Each differential $d_r$ is a derivation with respect to the total degree \cite[Chap.~II, Section~8, Theorem~3, pp.~455--456]{Serre}.

We prove $d_r=0$ by induction on $r\ge2$. Suppose that $d_j=0$ for $2\le j<r$, an empty condition for $r=2$. For each such $j$, the next page $E_{j+1}=H(E_j,d_j)$ inherits its multiplication from $E_j$. Every element of $E_j$ is a cycle and the space of boundaries is zero. Thus the map sending each cycle to its class identifies $E_j$ with $E_{j+1}$ as a bigraded algebra. Composing these isomorphisms yields
\[
 E_r\cong E_2\cong H^*(B)\otimes_\Q H^*(X)
\]
as bigraded algebras.

For $\lambda\in\Hom_{\Q}(H^r(B),\Q)$ define on each $H^b(X)$
\begin{equation}\label{Dl}
 D_\lambda(x)=(\lambda\otimes\mathrm{id})d_r^{0,b}(1\otimes x)
                  \in H^{b+1-r}(X).
\end{equation}
For homogeneous $x,y\in H^*(X)$ of even degrees the product rule is
\begin{align*}
 d_r(1\otimes xy)
  &=d_r(1\otimes x)(1\otimes y)+(1\otimes x)d_r(1\otimes y),\\
 D_\lambda(xy)&=D_\lambda(x)y+xD_\lambda(y).
\end{align*}
The derivation rule for $d_r$ contributes the sign $(-1)^{|x|}$, and moving $x$ past a class of degree $r$ on the base contributes $(-1)^{r|x|}$. Both signs are $+1$ since $|x|$ is even. Since $1-r<0$, we have $D_\lambda\in\Der^{<0}_{\Q}H^*(X)=0$ by hypothesis. To see that $d_r^{0,b}=0$, write $d_r(1\otimes x)=\sum_{i=1}^m u_i\otimes z_i$ with the $u_i\in H^r(B)$ linearly independent. Choose functionals $\lambda_i$ with $\lambda_i(u_j)=\delta_{ij}$. Then $z_i=D_{\lambda_i}(x)=0$ for every $i$. Also $d_r^{a,0}=0$ since $1-r<0$. Every pure tensor is $(u\otimes1)(1\otimes x)$, so $d_r=0$. This completes the induction. The edge homomorphism now gives
\[
            \im \iota^*=E_\infty^{0,*}=E_2^{0,*}=H^*(X).
\]
\end{proof}

\subsection{Equivalence of the universal assertions}

The rational algebraic formulation of the conjecture appears in \cite[Section~39, Problem~1, p.~516]{FHT}. To compare it with Main Theorem~A we must also account for arbitrary positive weights and arbitrary fields of characteristic zero. Multiplying the weights by four gives a simply connected realization. Passing from a number field to $\Q$ can increase the number of variables, which is why the assertions below quantify over all $n$.\leadinto
\begin{theorem}\label{equiv}
The following universal assertions are equivalent.
\begin{enumerate}
\renewcommand{\labelenumi}{\textup{(\roman{enumi})}}
\setlength{\itemsep}{2pt}
\item Main Theorem~A holds for every field of characteristic zero and every $n$.
\item Main Theorem~A holds over $\Q$ for every $n$.
\item For every rationally elliptic $X$ with $\chi_\pi(X)=0$, all rationally orientable Serre fibrations with fibre $X$ have $E_2=E_\infty$ over $\Q$.
\item The Halperin conjecture holds for Serre fibrations of simply connected spaces as stated in Section~\ref{Aone}.
\end{enumerate}
\end{theorem}

\begin{proof}
We show
\[
  \text{(i)}\ \Rightarrow\ \text{(ii)}\ \Rightarrow\ \text{(iii)}\
      \Rightarrow\ \text{(iv)}\ \Rightarrow\ \text{(ii)},\qquad
  \text{(ii)}\ \Rightarrow\ \text{(i)} .
\]
\emph{(i) implies (ii).} Take $k=\Q$.

\smallskip\noindent
\emph{(ii) implies (iii).}
Choose a CW approximation $c\colon X'\to X$ of the fibre \cite[Theorem~1.4(i), p.~12]{FHT}. This weak homotopy equivalence induces isomorphisms on homotopy groups. It also induces an isomorphism of rational cohomology algebras by \cite[Theorem~4.15, p.~58]{FHT}, the universal coefficient theorem and naturality of the cup product. Hence $X'$ is rationally elliptic with $\chi_\pi(X')=0$, and Theorem~\ref{structure} applied to $X'$ gives the presentation \eqref{cohom} for $H^*(X)$. If $m=0$, then $H^*(X)=\Q$ and $\Der_{\Q}^{<0} H^*(X)=0$. If $m>0$, the quotient is finite-dimensional by \eqref{ell}. Order its defining equations by degree. For odd $s$, a graded derivation of degree $-s$ is zero by parity. For even $s$, \eqref{graded} is the ordinary Leibniz rule. Assertion (ii) applied to \eqref{cohom} therefore implies
\[
                         \Der_{\Q}^{<0} H^*(X)=0.
\]
Applying Lemma~\ref{meierlemma} to the original fibration with fibre $X$ gives (iii).

\smallskip\noindent
\emph{(iii) implies (iv).}
A simply connected base has trivial monodromy. By Theorem~\ref{structure}, $\chi(X)\ne0$ for a rationally elliptic $X$ implies $\chi_\pi(X)=0$.

\smallskip\noindent
\emph{(iv) implies (ii).}
We show that a nonzero negative-weight derivation over $\Q$ would yield a fibration for which the restriction to the fibre is not surjective. We use the construction with one odd generator from \cite[proof of Lemma~(2.5)(b), p.~333]{Meier} (see also \cite[Section~31, Example~3, p.~431]{FHT}). We determine the image of restriction directly from the cocycle equation \eqref{obstruction}.

We recall the conventions for Sullivan algebras \cite[Section~12, p.~138, and Section~14, p.~181]{FHT}. Let $V$ be a finite-dimensional positively graded $\Q$-vector space. Write $\Lambda V$ for the free graded-commutative algebra on $V$, polynomial on even generators and exterior on odd generators. A Sullivan algebra in this setting is $(\Lambda V,d)$, where $d$ is a derivation of degree one with $d^2=0$ and $V$ has an ordered homogeneous basis $v_1,\ldots,v_m$ satisfying
\[
             d v_i\in \Lambda(v_1,\ldots,v_{i-1}).
\]
It is minimal if $dV\subseteq\Lambda^{\ge2}V$, the span of products of at least two generators. For a commutative differential graded $\Q$-algebra $(C,d_C)$ with $H^0(C)=\Q$, a relative Sullivan inclusion $C\to (C\otimes\Lambda V,d)$ requires $d|_C=d_C$ and $dv_i\in C\otimes\Lambda(v_1,\ldots,v_{i-1})$. A quasi-isomorphism is a morphism inducing an isomorphism on cohomology.

Suppose $S=\Q[x_1,\ldots,x_n]$, $A=S/I$ is as in \eqref{mainsetup}, and $0\ne D\in\Der_{\Q}(A)_{-s}$ for some $s\in\Z_{>0}$. Choose representatives $Y_i\in S_{w_i-s}$ of $D(x_i+I)$. Since $D(f_l+I)=0$,
\[
       \sum_{i=1}^n Y_i\partial_i f_l\in I\cap S_{d_l-s}
            =\sum_{a=1}^n f_a S_{d_l-s-d_a}.
\]
The last equality follows by taking the component of weight $d_l-s$ in a representation of an element of $I$, as in \eqref{spanm}. Choose $b_{la}$ such that
\begin{equation}\label{liftD}
        \sum_i Y_i\partial_i f_l=\sum_{a=1}^n b_{la} f_a,\qquad
        b_{la}\in S_{d_l-s-d_a}.
\end{equation}
Use cohomological degrees four times the polynomial weights and form
\begin{equation}\label{koszul}
 \begin{gathered}
       M=(\Q[x_1,\ldots,x_n]\otimes\Lambda(y_1,\ldots,y_n),d),\\
       |x_i|=4w_i,\quad |y_l|=4d_l-1,\qquad
       dx_i=0,\quad dy_l=f_l .
 \end{gathered}
\end{equation}
For $0\le l\le n$ let $M_l$ be the subalgebra with all the $x_i$ and the first $l$ odd generators. Since $M_l=M_{l-1}\oplus M_{l-1} y_l$, the connecting homomorphism for $M_{l-1}\hookrightarrow M_l$ is multiplication by $f_l$ up to sign. By regularity in Lemma~\ref{free} it is injective on $S/(f_1,\ldots,f_{l-1})$. Induction on $l$ yields
\begin{equation}\label{cohkos}
         H^*(M_l)\cong S/(f_1,\ldots,f_l),\qquad H^*(M)\cong A
\end{equation}
in the rescaled degrees. The degree $-4s$ derivation $\Theta$ of the graded algebra underlying $M$ given by
\[
          \Theta x_i=Y_i,\qquad \Theta y_l=\sum_a b_{la}y_a
\]
commutes with $d$. Indeed, $d\Theta x_i=\Theta dx_i=0$ and $d\Theta y_l=\sum_a b_{la}f_a=\Theta dy_l$ by \eqref{liftD}. Hence $H(\Theta)=D$ under \eqref{cohkos} with the grading multiplied by four.

Let $|u|=4s+1$ and set
\begin{equation}\label{relmodel}
 \begin{gathered}
 (\Lambda(u),0)\ \longrightarrow\
 M'=(\Lambda(u)\otimes M,\partial)\
 \xrightarrow{\ \rho\ }(M,d),\\
 \partial u=0,\qquad \partial v=dv+u\Theta v\quad(v\in M),
 \end{gathered}
\end{equation}
where $\rho$ sets $u=0$. Since $u^2=0$ and its degree is odd,
$\partial^2v=u(\Theta d-d\Theta)v=0$. Order the $x_i$ by increasing weight and then the $y_l$ by increasing $d_l$. A variable occurring in $Y_i$ has weight $\le w_i-s<w_i$, and $b_{la}\ne0$ implies $d_a\le d_l-s<d_l$. Therefore the first arrow in \eqref{relmodel} is a relative Sullivan inclusion.

Write $A_{\rm PL}(Y)$ for the algebra of rational piecewise polynomial forms on a space $Y$. For a Sullivan algebra $N$, let $|N|$ be the geometric realization of the simplicial set whose $r$-simplices are morphisms of commutative differential graded algebras from $N$ to the polynomial differential forms on the standard $r$-simplex \cite[Section~17, pp.~247--248]{FHT}. The base algebra $\Lambda(u)$ has degree-zero part $\Q$ and augmentation ideal $(u)$. Since $\partial u=0$, the ideal $uM'$ is stable under $\partial$, and $M'/uM'=(M,d)$ via $\rho$. By \cite[Proposition~17.9, pp.~248--249]{FHT}, realization of \eqref{relmodel} yields a fibre bundle, hence a Serre fibration by \cite[Proposition~2.6, p.~33]{FHT},
\begin{equation}\label{realfib}
        X=|M|\xrightarrow{\,|\rho|\,}E=|M'|\longrightarrow
            B=|(\Lambda(u),0)|.
\end{equation}
The vertex of $B$ corresponds to the augmentation of $\Lambda(u)$. A simplex over this vertex is a morphism that sends $u$ to zero, so it factors uniquely through $\rho$. Geometric realization preserves this pullback by \cite[Proposition~17.4(ii), p.~243]{FHT}. Hence the inclusion of the fibre in \eqref{realfib} is $|\rho|$.

For each $N$ among $M,M'$ and $(\Lambda(u),0)$, every generator has degree at least three. The polynomial forms on a simplex of dimension at most one vanish in degrees greater than one. The simplicial set defining $|N|$ therefore has a single vertex and no nondegenerate $1$-simplices. In particular $|N|$ is a simply connected CW complex.

Since $H^1(N)=0$ and $N$ is finite-dimensional in each degree, \cite[Theorem~17.10(ii), p.~250]{FHT} gives a quasi-isomorphism $m_N\colon N\to A_{\rm PL}(|N|)$. The comparison maps $m_N$ are natural up to homotopy \cite[(17.14), p.~255]{FHT}. In particular, the two composites $A_{\rm PL}(|\rho|)\circ m_{M^\prime}$ and $m_M\circ\rho$ from $M^\prime$ to $A_{\rm PL}(|M|)$ induce the same map on cohomology. Together with the natural cohomology comparison \cite[Corollary~10.10, p.~126]{FHT}, this gives isomorphisms
\begin{equation}\label{naturality}
 \alpha_N\colon H^*(N)\xrightarrow{\sim}H^*(|N|),\qquad
             \iota^*\alpha_{M'}=\alpha_M H(\rho),\qquad \iota=|\rho|.
\end{equation}
By \eqref{cohkos}, $\dim_\Q H^*(X)=\dim_\Q A$ and $\chi(X)=\dim_\Q A>0$.

To check rational ellipticity when the $f_l$ may have linear terms, use \cite[Theorem~14.9, p.~187]{FHT} to write $M\cong M_{\min}\otimes C_{\rm ctr}$, where $M_{\min}=(\Lambda W,d_{\min})$ is minimal and $C_{\rm ctr}$ is a contractible Sullivan algebra. Thus the following arrows are quasi-isomorphisms.
\begin{equation}\label{minmodel}
          M_{\min}\ \hookrightarrow\ M\
                  \xrightarrow{\,m_M\,}\ A_{\rm PL}(X).
\end{equation}
Writing $M^+=\bigoplus_{i>0}M^i$, the inclusion and the projection given by the augmentation of $C_{\rm ctr}$ exhibit $W$ as a direct summand of $M^+/(M^+)^2$. Hence $\dim_\Q W<\infty$. The universal coefficient theorem gives finite-dimensional rational homology of $X$. By \cite[Theorem~15.11, p.~208]{FHT} applied to \eqref{minmodel},
\[
          W^q\cong\Hom_\Q(\pi_q(X)\otimes_{\Z}\Q,\Q)
                   \qquad(q\ge2).
\]
This proves \eqref{ell} for $X$.

For $v,w\in M$ the cocycle equation in $M'$ gives
\begin{equation}\label{obstruction}
 0=\partial(v+uw)=dv+u(\Theta v-dw)
        \quad\Longleftrightarrow\quad dv=0,\quad \Theta v=dw .
\end{equation}
Thus a cocycle $v$ with $[\Theta v]=0$ lifts to $v+uw$ by choosing $w$ with $dw=\Theta v$. Conversely, if a class lifts, it has a representative $v$ with $\Theta v$ exact by \eqref{obstruction}. This condition is independent of the representative, since $\Theta(v+dz)=\Theta v+d(\Theta z)$. As $H(\Theta)=D$, equations \eqref{cohkos} and \eqref{naturality} yield
\[
         \im\iota^*=\alpha_M(\im H(\rho))
                    =\alpha_M(\ker D)\subsetneq H^*(X).
\]
This contradicts the surjectivity of the edge homomorphism implied by (iv).

\smallskip\noindent
\emph{(ii) implies (i).}
Suppose a graded algebra $A$ as in \eqref{mainsetup} over a field $k$ of characteristic zero admits a nonzero derivation $D$ of weight $-s$ with $s>0$. Choose the representatives $Y_i$ and ring $\Lambda$ in Lemma~\ref{descent}. Taking $a=N=1$ in Lemma~\ref{specialize} gives a map from $\Lambda$ to a number field $L$. By Lemma~\ref{descent}, specialization preserves the dimension $\ell$ and gives a nonzero derivation of the same weight over $L$. We use $f_l,Y_i,D$ for the specialized equations, representatives and derivation. Put $d=[L:\Q]$ and choose a $\Q$-basis $e_1,\ldots,e_d$ of $L$. Define
\[
 P=\Q[X_{ia}:1\le i\le n,\ 1\le a\le d],\quad
 \deg X_{ia}=w_i,\quad z_i=\sum_{a=1}^d e_a X_{ia}\in L\otimes_\Q P .
\]
Define $F_{la},G_{ia}\in P$ by coefficient expansion in this basis,
\begin{equation}\label{weil}
    f_l(z)=\sum_{a=1}^d e_a F_{la},\qquad
    Y_i(z)=\sum_{a=1}^d e_a G_{ia}.
\end{equation}
Let $J\subseteq P$ be the ideal generated by the $F_{la}$. Since each nonzero $G_{ia}$ has weight $w_i-s$, the formula
\[
       D_P=\sum_{i=1}^n\sum_{a=1}^d G_{ia}\frac{\partial}{\partial X_{ia}}
\]
defines a $\Q$-derivation of $P$ of weight $-s$. We show that $D_P$ preserves $J$ and induces a nonzero derivation on $P/J$.

Let $L'$ be a normal closure of $L/\Q$ and $\Sigma=\Hom_{\Q\text{-alg}}(L,L')$ the set of $d$ embeddings of $L$ into $L'$ over $\Q$. For $\sigma\in\Sigma$ write $f_l^\sigma,Y_i^\sigma$ for the polynomials obtained by applying $\sigma$ to the coefficients. Separability gives
$L'\otimes_{\Q}L\simeq\prod_{\sigma\in\Sigma}L'$
via $c\otimes e\mapsto(c\sigma(e))_\sigma$. Thus $(\sigma(e_a))_{\sigma,a}$ is invertible. The change of variables
$Z_{i\sigma}=\sum_a\sigma(e_a)X_{ia}$ gives
\[
 \sum_a \sigma(e_a) F_{la}=f_l^\sigma(Z_{1\sigma},\ldots,Z_{n\sigma}),
 \qquad D_P Z_{i\sigma}=Y_i^\sigma(Z_{1\sigma},\ldots,Z_{n\sigma}),
\]
where $D_P$ is extended $L'$-linearly. Consequently
\begin{equation}\label{tensor}
 L'\otimes_{\Q}(P/J)
 \ \cong\ \bigotimes_{\sigma\in\Sigma}
   \frac{L'[Z_{1\sigma},\ldots,Z_{n\sigma}]}
        {(f_1^\sigma(Z_{\cdot\sigma}),\ldots,f_n^\sigma(Z_{\cdot\sigma}))}.
\end{equation}
Here $Z_{\cdot\sigma}$ is the tuple $(Z_{1\sigma},\ldots,Z_{n\sigma})$ and the tensor product is over $L'$. Each factor has dimension $\ell$ over $L'$ by base change along $\sigma$. Let $b_{lm}$, $1\le m\le n$, be the coefficients in the second identity of \eqref{jac} after specialization to $L$. Applying $\sigma$ to that identity and using the formula for $D_P Z_{i\sigma}$ gives
\[
 D_P\bigl(f_l^\sigma(Z_{\cdot\sigma})\bigr)
      =\sum_{m=1}^n b_{lm}^\sigma(Z_{\cdot\sigma}) f_m^\sigma(Z_{\cdot\sigma}).
\]
Thus $D_P$ preserves the defining ideal after extending scalars to $L'$. On each factor it induces the nonzero conjugate of $D$. Each factor embeds by tensoring with the units of the other factors, so the derivation on the tensor product is nonzero. Faithful flatness of $L'/\Q$ gives
\[
       \dim_\Q(P/J)=\ell^d,\qquad D_P(J)\subseteq J,\qquad
       0\ne\overline{D}_P\in\Der_\Q(P/J)_{-s},
\]
where $\overline{D}_P$ denotes the induced derivation. There are $nd$ variables and $nd$ homogeneous equations. Lemma~\ref{free} applies, contradicting (ii). The number of variables may increase in this implication.
\end{proof}

\section{Main Theorem A by specialization of identities}\label{second}
Both proofs of Main Theorem~A use Propositions~\ref{local} and~\ref{division}. The proof in Section~\ref{s4} specializes the algebra and the derivation and then invokes Main Theorem~B. Here we first apply Proposition~\ref{local} in characteristic zero. Lemma~\ref{powers}(i) allows us to retain only finitely many identities when passing to positive characteristic. We can then take $q=p$ in Proposition~\ref{division}, without requiring that specialization preserve the intermediate radical ideals. The prime is chosen after the identities and their exponents have been fixed. Example~\ref{leastpower} explains the significance of this choice. For a fixed prime $p$, the implication \eqref{transfer} can fail at $q=p$ when one uses homogeneous generators of the intermediate radicals and tests all columns.

\begin{proof}[Second proof of Main Theorem A]
Let $k$ be a field of characteristic zero. Suppose that the graded $k$-algebra $A$ in \eqref{mainsetup} admits a nonzero $k$-derivation $D$ of weight $-s$ for some $s>0$. Choose representatives $Y_i$ and a coefficient ring $\Lambda\subseteq k$ as in Lemma~\ref{descent}.

Fix $0\le j<n$ and use the notation of Section~\ref{s1}. The hypotheses \eqref{localhyp} hold in characteristic zero, so Proposition~\ref{local} applies. Put $\nn_T=\sqrt{(0)}\subset T$. For each $b\in\G_{j+1}$ lift the coefficients in \eqref{redrow} to $T$, so that
\begin{equation}\label{rowT}
 \nabla b=\alpha_b^\ast\nabla h+\sum_{a\in\G_j}\lambda_{ba}^\ast\nabla a
     +\sum_{l=j+2}^n c_{bl}^\ast\nabla f_l+\eta_b ,
 \qquad \eta_{bi}\in\nn_T\quad(1\le i\le n),
\end{equation}
where $\overline{\alpha_b^\ast}=\alpha_b$, $\overline{\lambda_{ba}^\ast}=\lambda_{ba}$, $\overline{c_{bl}^\ast}=c_{bl}$ and $\eta_b=(\eta_{bi})_{i=1}^n$.

For each pair $(b,l)$ with $l>j+1$, we have $\overline{c_{bl}^\ast}\in\sqrt{t\cN}$ by \eqref{powerN}. Since $t$ acts on $R$ as $h$, Lemma~\ref{powers}(i) gives
\begin{equation}\label{powerR}
                  (c_{bl}^\ast)^v\in hR
                  \qquad\text{for all sufficiently large }v.
\end{equation}

Choose an integer $N_j\ge1$ so that \eqref{powerR} holds for every $c_{bl}^\ast$ and $v\ge N_j$, and $\eta_{bi}^{N_j}=0$ for all $b,i$. From \eqref{basechange} and \eqref{injections} choose common denominators $Q\in P\setminus\{0\}$ and $u\in P\setminus(t)$ with
\begin{align*}
 \beta_b:=Q \alpha_b^\ast,\quad \mu_{ba}:=Q \lambda_{ba}^\ast,\quad
 \gamma_{bl}:=Q c_{bl}^\ast,\quad\varepsilon_{bi}:=Q\eta_{bi}&\in B_j,\\
 r_{bl,v}:=u(c_{bl}^\ast)^v/h&\in B_j\qquad(N_j\le v<2N_j).
\end{align*}
For the first line we clear the denominators of finitely many elements of $T=(P\setminus\{0\})^{-1}B_j$. For the second line, \eqref{powerR} gives $(c_{bl}^\ast)^v/h\in R=(P\setminus(t))^{-1}B_j$, so we can clear these denominators using a single $u$ outside $(t)$. We retain only the exponents $N_j\le v<2N_j$ in order to specialize a finite list of identities. In $B_j$ we obtain
\begin{align}
 Q\nabla b
  &=\beta_b\nabla h+\sum_{a\in\G_j}\mu_{ba}\nabla a
           +\sum_{l=j+2}^n\gamma_{bl}\nabla f_l+\varepsilon_b ,
             \label{polyrow}\\
 \varepsilon_{bi}^{N_j}&=0 \qquad(1\le i\le n),\label{nilrow}\\
 u\gamma_{bl}^{\,v}&=hQ^{\,v}r_{bl,v}
       \qquad(j+2\le l\le n,\ N_j\le v<2N_j). \label{polydiv}
\end{align}
Here $\varepsilon_b=(\varepsilon_{bi})_{i=1}^n$. Both sides of these equations belong to $B_j$ and agree in $T$, so \eqref{injections} justifies the equalities.

\medskip\noindent
\emph{Polynomial identities before specialization.}
Let $\rho_j\colon S\to B_j$ be the quotient map. Define $\ev_j\colon P_j\to S$ by $\ev_j(H)=H(f_{j+1},\ldots,f_n)$, so $\theta_{j,k}=\rho_j\circ\ev_j$. Choose a polynomial representative $\wt z\in S$ for each entry $z\in B_j$ used as a coefficient in \eqref{polyrow}--\eqref{polydiv}. For each $b,i$ set
\begin{equation}\label{explicitidentity}
 \begin{aligned}
 E_{bi}:={}&\ev_j(Q)\,\partial_i b
        -\wt\beta_b\,\partial_i h
        -\sum_{a\in\G_j}\wt\mu_{ba}\,\partial_i a\\
           &-\sum_{l=j+2}^n\wt\gamma_{bl}\,\partial_i f_l
        -\wt\varepsilon_{bi}\in S .
 \end{aligned}
\end{equation}
The $i$th coordinate of \eqref{polyrow} says that $\rho_j(E_{bi})=0$. Since $\ker\rho_j=J_j$, equations \eqref{polyrow}--\eqref{polydiv} are equivalent to the existence of $a_{bi,d},b_{bi,d},c_{blv,d}\in S$ with
\begin{equation}\label{witnesses}
\begin{gathered}
 E_{bi}=\sum_{d=1}^j a_{bi,d}f_d,\qquad
 \wt\varepsilon_{bi}^{N_j}=\sum_{d=1}^j b_{bi,d}f_d,\\
 \ev_j(u)\wt\gamma_{bl}^{\,v}-h\ev_j(Q)^{v}\wt r_{bl,v}
        =\sum_{d=1}^j c_{blv,d}f_d .
\end{gathered}
\end{equation}
The sums are zero for $j=0$.

\medskip\noindent
\emph{Specialization.}
For each $0\le j<n$, denote the two chosen polynomials in $P_j$ by $Q_j,u_j$. Let $\mathcal P_j$ consist of the elements of $\G_j\cup\G_{j+1}$, all the representatives in \eqref{explicitidentity}--\eqref{witnesses}, the polynomials $a_{bi,d},b_{bi,d},c_{blv,d}$ there, and $Q_j,u_j$. Enlarge the coefficient ring by setting
\[
 \Lambda'=\Lambda\Bigl[\bigcup_{0\le j<n}\ \bigcup_{g\in\mathcal P_j}
                   \operatorname{coeff}(g)\Bigr],\qquad
 N=\max_{0\le j<n}N_j .
\]
For each $j$ choose nonzero coefficients $\zeta_j$ of $Q_j$ and $\xi_j$ of $u_j(0,\mathbf t')$. Applying Lemma~\ref{specialize} to $\Lambda'$ and $a=\prod_{j=0}^{n-1}\zeta_j\xi_j$ gives a map $\sigma\colon\Lambda'\to\kappa$ to a finite field with $\operatorname{char}\kappa=p>N$ and $\sigma(a)\ne0$. Lemma~\ref{descent} applied to $\sigma|_\Lambda$ gives $D^\sigma\ne0$.

Use a hat for coefficientwise application of $\sigma$. For every $0\le i\le n$ put
\[
 \hB_i=\kappa[x_1,\ldots,x_n]/(\hf_1,\ldots,\hf_i),\qquad
 \hG_i=\{\widehat a:a\in\G_i\}.
\]
In particular $\hB_0=\kappa[x_1,\ldots,x_n]$ and $\hB_n=A^\sigma$. The variable restrictions $\hG_i\subseteq\kappa[x_l:l\in L_i]$ are preserved, and
\[
 \hG_0=\varnothing,\qquad \hG_n=\{x_1,\ldots,x_n\}.
\]
These are all the requirements on the sets $\Fam_i$ in Proposition~\ref{division} apart from \eqref{transfer}. In particular, the specialized sets need not generate the radicals of the specialized ideals.

Now fix $0\le j<n$ and write $Q=Q_j$, $u=u_j$ and $\hh=\hf_{j+1}$. For each coefficient $z\in B_j$ with chosen representative $\wt z$, let $\widehat z$ denote the class of $\widehat{\wt z}$ in $\hB_j$. This notation uses only the chosen representatives over $\Lambda'$. No map $k\to\kappa$ is required. The parameters in $P_{j,\kappa}$ act on $\hB_j$ by $t_l\mapsto\hf_l+(\hf_1,\ldots,\hf_j)$. Evaluation and formal differentiation commute with coefficientwise specialization. Applying $\sigma$ to \eqref{witnesses} therefore gives the specialized identities \eqref{polyrow}--\eqref{polydiv} in $\hB_j$.

\medskip\noindent
\emph{The exponent $q=p$.}
Fix $b\in\G_{j+1}$ and $U\in\hB_j^n$ with $[\hh,U]_p=0$ and $[\widehat a,U]_p=0$ for each $a\in\G_j$. Apply the $p$th power map entrywise to the reduction of \eqref{polyrow}, then multiply the resulting row by $U$. Since $p>N_j$, equation~\eqref{nilrow} gives $\widehat\varepsilon_{bi}^{\,p}=0$. Thus
\begin{equation}\label{reducedrow}
   \widehat Q^{\,p}[\widehat b,U]_p
       =\sum_{l=j+2}^n\widehat\gamma_{bl}^{\,p}[\hf_l,U]_p .
\end{equation}
Write $p=mN_j+\rho$ with $m\ge1$ and $0\le \rho<N_j$. To use only the identities retained in \eqref{polydiv}, write $p=(m-1)N_j+(N_j+\rho)$. Both $N_j$ and $N_j+\rho$ lie in the interval $[N_j,2N_j)$. Multiplying the corresponding identities, with the first one used $m-1$ times, gives
\begin{align}
 \widehat u^{\,m}\widehat\gamma_{bl}^{\,p}
  &=(\widehat u\,\widehat\gamma_{bl}^{\,N_j})^{m-1}
    (\widehat u\,\widehat\gamma_{bl}^{\,N_j+\rho})\notag\\
  &=\hh^{\,m}\widehat Q^{\,p}
       \widehat r_{bl,N_j}^{\,m-1}\widehat r_{bl,N_j+\rho}.
       \label{powerspec}
\end{align}
Substituting \eqref{powerspec} into $\widehat u^{\,m}$ times \eqref{reducedrow} gives
\[
 \widehat Q^{\,p}\widehat u^{\,m}[\widehat b,U]_p
       \in \widehat Q^{\,p}\hh\hB_j .
\]
Since the chosen coefficient $\sigma(\zeta_j)$ of $\widehat Q$ is nonzero, $\widehat Q\ne0$ in $P_{j,\kappa}$. As $\hB_j$ is free over $P_{j,\kappa}$ by Lemma~\ref{free}, multiplication by $\widehat Q^{\,p}$ on $\hB_j$ is injective. We cancel this factor before reducing modulo $\hh$, since $\widehat Q$ may vanish modulo $t_{j+1}$. Hence
\[
          \widehat u^{\,m}[\widehat b,U]_p\in\hh\hB_j .
\]
Let $\widehat\tau_j\colon\hB_j\to\hB_{j+1}=\hB_j/\hh\hB_j$ be the quotient map. Under this map $t_{j+1}$ acts as zero, so the image of $\widehat u$ is the polynomial $\widehat u(0,\mathbf t')$ in the remaining parameters. We obtain
\[
 \widehat u(0,\mathbf t')^{\,m}\,\widehat\tau_j([\widehat b,U]_p)=0
 \quad\Longrightarrow\quad
 \widehat\tau_j([\widehat b,U]_p)=0 .
\]
Indeed, $\sigma(\xi_j)\ne0$ is a coefficient of $\widehat u(0,\mathbf t')\in P_{j+1,\kappa}$, and $\hB_{j+1}$ is free over this polynomial ring. When $j=n-1$, the parameter ring is $\kappa$ and the factor is a nonzero scalar. Thus $[\widehat b,U]_p\in\hh\hB_j$. Since $j$ was arbitrary, \eqref{transfer} holds at every stage with the same $q=p$ and $\Fam_i=\hG_i$ for $0\le i\le n$. Proposition~\ref{division} contradicts $D^\sigma\ne0$.
\end{proof}

\section{Branch conditions and powers of Frobenius}\label{examples}
The examples in this appendix examine two questions about the proof of Main Theorem~B. How far does Theorem~\ref{tame} extend the numerical bound $p>\ell$? How large a Frobenius power can the proof require when the intermediate rings are nonreduced or nonnormal? Throughout we use the notation of Sections~\ref{s1}--\ref{s3}.

We first compare the branch criterion with the length bound in Main Theorem~B. For each odd prime $p$ we obtain examples of length $2p$ satisfying the criterion. Other members of the same family show that the criterion is only sufficient, even if one may change the homogeneous generating pair of the ideal.\leadinto
\begin{example}\label{axes}
Let $k$ have characteristic $p>0$ and put $S=k[x,y]$. Fix integers $a,b\ge2$ with $p\nmid ab$ and set
\begin{equation}\label{axesdata}
 \deg x=b,\quad \deg y=a,\qquad
 f=xy,\quad g=x^a+y^b,\qquad A=k[x,y]/(f,g).
\end{equation}
Here $\deg f=a+b\le ab=\deg g$. Since $xg-y^{b-1}f=x^{a+1}$ and $yg-x^{a-1}f=y^{b+1}$, Lemma~\ref{free} gives $\ell=a+b$. We verify \eqref{localhyp} for the ordering $(f,g)$.

For $j=0$ we have $F=k(f,g)$ and $T=k(x,y)=F(x)$, since $y=f/x$. Put $P_*(X)=X^{a+b}-gX^b+f^b\in F[X]$. Then
\[
 P_*(x)=0,\qquad P_*'(x)=x^{b-1}(a x^a-b y^b)\ne0 .
\]
Thus $T/F$ is separable. The ring $R$ is a localization of $k[x,y]$, hence integrally closed in $T$. Since it is integral over $\cO=k(g)[f]_{(f)}$, it equals $\cN$. The only primes above $(f)$ are generated by $x$ and by $y$, respectively. Both survive localization because $g$ restricts to a transcendental element on each axis. Thus
\[
 \begin{array}{c|c|c}
 V & e_V & \kappa_V/F_0\\ \hline
 k[x,y]_{(x)} & 1 & k(y)/k(y^b)\\
 k[x,y]_{(y)} & 1 & k(x)/k(x^a)
 \end{array}
\]
and both residue extensions are separable.

For $j=1$ the two ideals $(x)$ and $(y)$ in $k[x,y]/(xy)$ become comaximal upon inverting $g$. Localizing further over $k[g]$ gives
\[
 T=k(x)\times k(y),\qquad g\longmapsto (x^a,y^b),\qquad
 \cN=k[x]_{(x)}\times k[y]_{(y)}.
\]
On the first axis, $k[x]$ is free over $k[x^a]$ with basis $1,x,\ldots,x^{a-1}$. The only prime above $(x^a)$ is $(x)$, so localization at $(x^a)$ gives $k[x]_{(x)}$, finite over $k[g]_{(g)}$. This ring is integrally closed in $k(x)$. The same argument with $y^b$ gives the second factor. The two field extensions of $k(g)$ are separable, the residue fields are $k$, and the ramification indices are $a,b$. Theorem~\ref{tame} now gives vanishing. For $p=5$ and $(a,b)=(3,2)$ we obtain $\ell=p$. For every odd $p$, taking $(a,b)=(p+1,p-1)$ gives $\ell=2p$. For $p=2$ take $a=b=3$, giving $\ell=6$.

The vanishing itself holds for all $a,b\ge2$, even when $p\mid ab$. For a derivation of weight $-s<0$ choose homogeneous representatives $Y_x,Y_y$ of its values on $x,y$. Differentiating the relation $xy=0$ gives
\[
 yY_x+xY_y\in (f,g)\cap S_{a+b-s}=0,
\]
since both defining equations have degree at least $a+b$. Thus $x\mid Y_x$ and $y\mid Y_y$ in $k[x,y]$. Since $Y_x\in S_{b-s}$ and $Y_y\in S_{a-s}$, both vanish.

In fact, for $a=p$ and $b=3$, no choice of a homogeneous generating pair of the same ideal in this weighted polynomial ring makes the criterion apply. Indeed, $\deg f=p+3<3p=\deg g$. The classes of $f,g$ form a basis of $I/(x,y)I$ for $I=(f,g)$, since $f$ has the least possible degree in $I\setminus\{0\}$ and $g\notin(f)$. Hence any homogeneous generating pair in order of nondecreasing degree has the form
\[
       f'=\lambda xy,\qquad
       g'=\mu(x^p+y^3)+vxy,\qquad
       \lambda,\mu\in k^\times,\quad v\in S_{2p-3}.
\]
At $j=1$, the restriction of $g'$ to $y=0$ is $\mu x^p$. The branch $k[x]_{(x)}$ therefore has index $p$, in violation of \eqref{localhyp}.
\end{example}

To see why Theorem~\ref{tame} requires the ramification indices to be prime to $p$, we examine the branches of Example~\ref{wild}. For odd $p$ all the relevant field extensions are separable, yet one index divisible by $p$ produces a pole in \eqref{fieldexp} and the implication \eqref{transfer} fails.\leadinto
\begin{example}\label{failure}
Use the notation of \eqref{wilddef} and take $j=0$. The extension $k(x,y)/k(f,g)$ is separable. Indeed, putting $N=p(2p+2)$, the element $y$ is a root of
\[
 Q(X)=X^{N+p+1}-gX^N+f^{2p+2},\qquad Q'(y)=y^{N+p}\ne0,
\]
and $x=f/y^p$. As above, $R=\cN$. Since $g\bmod y=x^{2p+2}$ is transcendental over $k$, the ring $V=k[x,y]_{(y)}$ occurs above $(f)$ and $e_V=\ord_V(xy^p)=p$. Its residue field extension is $k(x)/k(x^{2p+2})$, separable for odd $p$ and inseparable for $p=2$. The other branch, at $(x)$, has index one and residue field extension $k(y)/k(y^{p+1})$, which is always separable. The coefficient of $\dd g$ in $\dd(xy)$ has order $-p$ at $(y)$ and order $1$ at $(x)$. In fact
\[
 \dd f=y^p\dd x,\qquad
 \dd g=2x^{2p+1}\dd x+y^p\dd y,\qquad
 \dd(xy)=\left(y^{1-p}-\frac{2x^{2p+2}}{y^{2p}}\right)\dd f+
          \frac{x}{y^p}\dd g .
\]
As $\sqrt{(f)}=(xy)$ we may take $\G_1=\{xy\}$. For every positive power $q$ of $p$, take the column $U=\binom{0}{x^q}\in B_0^2$. Then
\[
              [f,U]_q=0,\qquad [xy,U]_q=x^{2q}\notin fB_0.
\]
Thus \eqref{transfer} fails already at $j=0$.

At $j=1$ the reduction of $B_1$ is $k[x,y]/(xy)$. After inverting $g$, the two axes are disjoint. Passing to the generic fibre gives
\[
            T_{\red}=k(x)\times k(y),\qquad
            g\longmapsto (x^{2p+2},y^{p+1}).
\]
As in Example~\ref{axes}, both residue fields are $k$ and the indices are $2p+2$ and $p+1$. For odd $p$ these indices are prime to $p$ and both function field extensions at this stage are separable. Thus for odd $p$ the only failure of \eqref{localhyp} at either stage is the index $p$ along $y=0$ at $j=0$. The nonzero derivation in Example~\ref{wild} shows that the index condition cannot be omitted even when all generic and residue field extensions are separable. For $p=2$ the residue field extension at $(y)$ for $j=0$ is inseparable, and at $j=1$ the $x$-axis has index $6$ and inseparable function field extension $k(x)/k(x^6)$.

Together, Examples~\ref{wild} and~\ref{axes} show that $p\nmid\ell$ is neither sufficient nor necessary for vanishing.
\end{example}

We next test the residue field hypothesis in Theorem~\ref{tame}. Here every ramification index is prime to $p$ and every extension at a generic point is separable. A single inseparable residue extension nevertheless permits negative-weight derivations.\leadinto
\begin{example}\label{insep}
Let $k=\mathbb F_p$ with $p\ge5$. Give $S=k[x,y,z]$ the weights $(p,1,2)$ and set
\[
 f_1=z^p-xy^p,\qquad f_2=y^{2p+1},\qquad f_3=x^3+y^{3p-2}z .
\]
Their degrees are $2p,2p+1,3p$, in strictly increasing order. Put $I=(f_1,f_2,f_3)$. Every prime containing $I$ contains first $y$, then $z$, then $x$. Thus $A=S/I$ is finite-dimensional and $\ell=3p(2p+1)$ by Lemma~\ref{free}.

Write $\partial_z=\partial/\partial z$ and use the same notation for the induced derivation. We claim that
\begin{equation}\label{allinsep}
 \Der_k(A)_{<0}
   =\underbrace{k\,y\partial_z}_{\text{weight }-1}
      \ \oplus\ \underbrace{k\,\partial_z}_{\text{weight }-2}.
\end{equation}
Indeed, let $D$ have weight $-r<0$ and represent its values on the classes of $x,y,z$ by $Y_x\in S_{p-r}$, $Y_y\in S_{1-r}$ and $Y_z\in S_{2-r}$. Differentiating the first relation gives
\[
          -y^pY_x\in I\cap S_{2p-r}=0,
\]
so $Y_x=0$ in $S$. Only $r=1$ allows a nonzero $Y_y$, in which case $Y_y\in k$ and the second relation gives
\[
           y^{2p}Y_y\in I\cap S_{2p}=k(z^p-xy^p).
\]
Comparing the coefficients of $z^p$ gives $Y_y=0$. The remaining value $Y_z$ belongs to $ky$ for $r=1$ and to $k$ for $r=2$, and is zero for $r>2$. Conversely, $Y_z\partial_z$ annihilates $f_1,f_2$ and sends $f_3$ to $Y_z y^{3p-2}=Y_z y^{p-3}f_2$. Both $y$ and $1$ have nonzero images in $A$, which proves \eqref{allinsep}.

We verify the field and ramification conditions at each stage. Since $f_1$ is primitive and linear in $x$ over $k[y,z]$, it is irreducible. Hence $B_0$ and $B_1$ are domains. At either stage the localization $T$ is a finite-dimensional domain over $F$, hence the fraction field of $B_j$. Write $a=f_1$ in $B_0$ and $a=0$ in $B_1$, so that $a\in F$ in both cases. Put $s=z/y$ in $T$. Then $x=s^p-a/y^p$ and $T=F(y,s)$. First $y$ satisfies $Y^{2p+1}-f_2=0$, whose derivative at $y$ is $y^{2p}\ne0$. Next $s$ is a root of
\[
             (X^p-a/y^p)^3+y^{3p-1}X-f_3\in F(y)[X],
\]
whose derivative is $y^{3p-1}\ne0$. Thus $T/F$ is separable for both $j=0$ and $j=1$.

At $j=0$, $R$ is a localization of the normal domain $S$, so $R=\cN$. The prime $(f_1)$ survives localization because $f_2,f_3$ remain algebraically independent modulo $f_1$ by \eqref{freeBj}. It gives the unique prime above $(t_1)$, with index one. Its residue field extension is $\Frac B_1/k(f_2,f_3)$, just proved separable.

At $j=1$, inverting $y$ eliminates $x$ by $x=(z/y)^p$, so that $B_1[1/y]=k[y,y^{-1},s]$ with $y,s$ algebraically independent. Thus $B_1=k[y,ys,s^p]$, and adjoining the integral element $s$ gives its normalization $k[y,s]$. Write
\[
       t=f_2=y^{2p+1},\qquad u=f_3=s^{3p}+y^{3p-1}s.
\]
Localizing $k[y,s]$ at $k[t,u]\setminus(t)$ gives $\cN$. The only prime above $(t)$ comes from $(y)$, since $u$ restricts to the transcendental element $s^{3p}$ there. The index is $2p+1$, but the residue extension $k(s)/k(s^{3p})$ has inseparable degree $p$. Indeed, $k(s)/k(s^p)$ is purely inseparable of degree $p$, whereas $k(s^p)/k(s^{3p})$ is separable of degree $3$.

At $j=2$, $\sqrt{J_2}=(y,z)$ and $(B_2)_{\red}=k[x]$, with $f_3$ mapping to $x^3$. Thus $T_{\red}=k(x)$ is separable over $k(x^3)$, and the only branch has index $3$ and residue field $k$. All ramification indices are therefore prime to $p$.

The failure of \eqref{valcoef} and \eqref{transfer} can be seen directly at $j=1$. Take $\G_1=\{f_1\}$, $\G_2=\{y,z\}$ and $b=z$. Comparing coefficients of $\dd s$ in $\dd(ys)=\alpha\,\dd t+c\,\dd u$ gives
\[
             y=c\,y^{3p-1},\qquad c=y^{2-3p}.
\]
This coefficient has negative valuation at $(y)$. For every $q=p^r$ with $r\ge1$, the column $U=(0,0,1)^{\mathsf T}$ satisfies
\[
 [f_1,U]_q=[f_2,U]_q=0,\qquad [z,U]_q=1\notin f_2 B_1 .
\]
\end{example}

Even when Theorem~\ref{tame} applies, the first Frobenius map need not kill the nilpotents of $T$. This is why the proof of Theorem~\ref{tame} uses an iterate of Frobenius to define the map in \eqref{phi}.\leadinto
\begin{example}\label{nilpotentexample}
Over $k=\mathbb F_3$ take $(\deg x,\deg y)=(1,2)$ and $(f_1,f_2)=(x^a,y^2)$ with $a=2$ or $4$. Here $\ell=2a>3$. For $j=0$ the extension $k(x,y)/k(x^a,y^2)$ is separable, the only prime of $R$ above $(x^a)$ is $(x)R$, the index is $a$ and the residue extension is $k(y)/k(y^2)$. For $j=1$,
\[
 T=k(y)[x]/(x^a),\qquad T_{\red}=k(y),\qquad
 F=k(y^2),\qquad V=k[y]_{(y)} .
\]
The extension $k(y)/k(y^2)$ is separable, $e_V=2$ and $\kappa_V=k$. Thus Theorem~\ref{tame} applies. When $a=4$, the class $\xi$ of $x$ in $T$ satisfies $\bar\xi=0$ in $T_{\red}$ but $\xi^3\ne0$ in $T$. Hence the rule $\bar z\mapsto z^3$ in \eqref{phi} would be ill-defined, whereas $\bar z\mapsto z^9$ is well-defined.

For comparison, take $\Fam_1=\{x\}$. Then \eqref{transfer} already holds for $q=3$. Indeed, at $j=0$ the equation $[x^a,U]_3=0$ forces $U_x=0$ since $3\nmid a$. At $j=1$ we have $U_x=0$ and $(2y)^3U_y=0$ in $B_1$. As $y$ is a nonzerodivisor, $U_y=0$ as well. Thus the power needed to define $\Phi_q$ can exceed the one needed in Proposition~\ref{division}.
\end{example}

Positive valuation in Proposition~\ref{local} is measured in the normalization. Main Theorem~B requires divisibility in the original ring. Even for a domain the two tests differ, and the gaps in a numerical semigroup determine the first exponent that gives divisibility in the next example.\leadinto
\begin{example}\label{nonnormal}
Let $k=\mathbb F_{173}$ and give $S=k[x,y,z]$ the weights $(3,4,1)$. In the indicated order take
\[
 f_1=y^3-x^4,\qquad f_2=x^3(xz+y),\qquad f_3=z^{13}.
\]
Their degrees are $12,13,13$. A prime containing all three equations contains $z$, then $x$ or $y$, and hence both by $f_1$. Lemma~\ref{free} gives $\ell=169<173$, so \eqref{localhyp} holds by the argument proving Main Theorem~B.

Take $j=1$. The substitution $x=s^3$, $y=s^4$ identifies $B_1$ with $k[s^3,s^4,z]$. Indeed, after division by $y^3-x^4$ the terms of $y$-degree $0,1,2$ have distinct $s$-degrees modulo $3$. Since $s=y/x$ in the fraction field and $s^3=x$, the normalization is $k[s,z]$. Set
\[
 b=xz+y=s^3(z+s),\qquad t=f_2=s^{12}(z+s),\qquad u=f_3=z^{13}.
\]
Every prime containing $J_2$ contains $b$, since $x^3b\in J_2$ and $x$ in such a prime implies $y$ is in it as well. Modulo $b$, the image of $f_1$ is $-x^3(z^3+x)$. The factors $x$ and $z^3+x$ are distinct irreducibles in $k[x,z]$. Thus $\sqrt{J_2}=(b,x(z^3+x))$, and we may use these two generators for $\G_2$.

Put $W=k[t,u]\setminus(t)$. Here $R=R_{\red}=W^{-1}B_1$ and $\cN=W^{-1}k[s,z]$. The two primes above $(t)$ come from $(s)$ and $(s+z)$, both of which survive because $u=z^{13}$ remains transcendental on each branch. The orders of $t$ at these primes are $12$ and $1$. To determine the coefficient of $\dd u$ in \eqref{fieldexp}, write $\dd b=\alpha\,\dd t+c\,\dd u$ in $k(s,z)$. Comparing the coefficients of $\dd s$ and $\dd z$ in turn gives
\[
 \alpha=\frac{s^2(3z+4s)}{s^{11}(12z+13s)},\qquad
 c=\frac{s^3-\alpha s^{12}}{13z^{12}}
   =\frac{9s^3(z+s)}{13z^{12}(12z+13s)} .
\]
The orders of $c$ at $(s)$ and $(s+z)$ are $3$ and $1$, respectively.

Expand at $s=0$ over $k(z)$. Every element of $B_1$ has exponents in the semigroup generated by $3$ and $4$. The same holds for each inverse of $v(t,u)\in W$, since $v(0,z^{13})\ne0$ and the geometric series for the inverse involves only sums of these exponents. Thus no element of $R$ has a nonzero term of degree $5$ in $s$. On the other hand,
\[
 c\equiv\frac{3s^3}{52z^{12}}
   \left(1-\frac{s}{12z}+\frac{13s^2}{144z^2}\right)
       \pmod{s^6 k(z)[[s]]}.
\]
The coefficient of $s^5$ is $1/(192z^{14})\ne0$, so $c\notin R$.

We now determine exactly which powers of $c$ belong to $tR$. For every positive integer $v$,
\begin{equation}\label{sharpconductor}
                         c^v\in tR \quad\Longleftrightarrow\quad v\ge6 .
\end{equation}
For $v<4$, the order of $c^v/t$ at $(s)$ is $3v-12<0$. For $v=4,5$ this order is nonnegative, so we use the gaps in the semigroup $\langle 3,4\rangle$. Put $X=s/z$. In $k(z)((s))$ we have
\[
 \frac{c^v}{t}
   =\frac{1}{z}\left(\frac{3}{52z^{12}}\right)^v s^{3v-12} U_v(X),
 \qquad U_v(X)=(1+X)^{v-1}\left(1+\frac{13}{12}X\right)^{-v}.
\]
Expanding the two units gives
\[
 U_4(X)\equiv 1-\frac43 X\pmod{X^2},\qquad
 U_5(X)\equiv 1-\frac{17}{12}X+\frac{31}{16}X^2\pmod{X^3}.
\]
Both $-4/3$ and $31/16$ are nonzero in $k$. Thus $c^4/t$ has a nonzero term of degree $1$ in $s$, and $c^5/t$ has a nonzero term of degree $3+2=5$. Neither degree belongs to $\langle 3,4\rangle$, so neither quotient belongs to $R$.

Conversely, every integer at least $6$ belongs to $\langle 3,4\rangle$, whence $s^6 k[s,z]\subseteq B_1$ and $s^6\cN\subseteq R$. For $v\ge6$ the orders of $c^v/(ts^6)$ at $(s)$ and $(s+z)$ are $3v-18$ and $v-1$, respectively. Both are nonnegative. These are all the maximal ideals of $\cN$, so $c^v/(ts^6)\in\cN$ and $c^v/t\in s^6\cN\subseteq R$. This proves \eqref{sharpconductor}. In particular $c^{173}\in tR$ although $c\notin R$.
\end{example}

Examples~\ref{nilpotentexample} and~\ref{nonnormal} explain why the proof of Theorem~\ref{tame} must address both nilpotents and divisibility. We now ask how many iterations the implication \eqref{transfer} itself can require. The answer depends on the intermediate sets and on the columns being tested. With homogeneous generators of the radicals and all columns allowed, the number of iterations is unbounded even for three variables of weight one.\leadinto
\begin{example}\label{leastpower}
Fix an odd prime $p$ and an integer $r\ge1$. Put $m=p^r-1$. In the standard graded ring $S=\mathbb F_p[x,y,z]$ take the equations in the following order.
\[
       f_1=x^2,\qquad f_2=h=y^m z+xz^m,\qquad
       f_3=g=y^{m+2}+z^{m+2}.
\]
Let $I=(x^2,h,g)$. Modulo $x$ the second equation becomes $y^mz$, and $g$ restricts to a power of the coordinate on each axis. Hence
\[
       \sqrt{J_1}=(x),\qquad \sqrt{J_2}=(x,yz),\qquad
       \sqrt{J_3}=(x,y,z).
\]
By Lemma~\ref{free} the length is $2(m+1)(m+2)$. This family satisfies the hypotheses of Theorem~\ref{tame}. Fix any homogeneous generating sets $\G_j$ as in \eqref{ends}--\eqref{Gdef} and put $\Fam_j=\G_j$. Let $q_{\min}$ be the least power $q=p^u$ with $u\ge1$ such that, for each $j=0,1,2$, the implication \eqref{transfer} holds for every column $U\in B_j^3$ satisfying the hypotheses of Proposition~\ref{division}. We will prove that
\begin{equation}\label{minimumq}
                          q_{\min}=p^{r+1}.
\end{equation}
For $p=3$ and $r=1$ we obtain the triple $x^2,y^2z+xz^2,y^4+z^4$ of length $24$, with $q_{\min}=9$.

\smallskip\noindent
\emph{The branches.}
At $j=0$ the only branch above $(x^2)$ is $(x)$, of index $2$. Its residue extension $\mathbb F_p(y,z)/\mathbb F_p(y^mz,g)$ is finite by \eqref{freeBj}. Since $m=-1$ and $m+2=1$ in $\mathbb F_p$,
\[
       \det\frac{\partial(y^mz,g)}{\partial(y,z)}
           =-y^{m-1}g\ne0 .
\]
Thus the relative differentials vanish and this extension is separable. At $j=1$ the reduction of $B_1$ is $\mathbb F_p[y,z]$. The branches $(y)$ and $(z)$ have indices $m$ and $1$, respectively. Each residue extension has the form $\mathbb F_p(v)/\mathbb F_p(v^{m+2})$ for the remaining coordinate $v$, and is separable. At these two stages the reduced rings are normal and the remaining parameters are algebraically independent on the indicated divisors, so these lists are exhaustive. At $j=2$ the normalization of $\mathbb F_p[y,z]/(yz)$ is $\mathbb F_p[y]\times\mathbb F_p[z]$. On each axis the index is $m+2$ and the residue field is $\mathbb F_p$.

\smallskip\noindent
\emph{The middle step.}
For $a,b\in S$ we have
\begin{equation}\label{twistedproduct}
       [ab,U]_q=a^q[b,U]_q+b^q[a,U]_q .
\end{equation}
In $B_1=S/(x^2)$ the equations for $\G_1$ are equivalent to $U_x=0$, since $\G_1$ contains a nonzero scalar multiple of $x$ and $x^q=0$. The equation for $h$ now reads
\[
       y^{(m-1)q}(y^qU_z-z^qU_y)=0 .
\]
Multiplication by $y$ is injective in $B_1$, and multiplication by $z$ is injective modulo $y^q$. Consequently the solutions are precisely $U=W(0,y^q,z^q)^{\mathsf T}$ with $W\in B_1$. For $E=y\partial_y+z\partial_z$ we have
\begin{equation}\label{eulerpair}
       [b,U]_q=W(Eb)^q,\qquad [yz,U]_q=2W(yz)^q .
\end{equation}

In $B_2$ the equality $y^{2m}z^2=x^2z^{2m}=0$ gives $(yz)^{2m}=0$. Inverting $z$ and eliminating $x=-y^mz^{1-m}$ gives
\[
         B_2[1/z]\cong\mathbb F_p[z,z^{-1},y]/(y^{2m}).
\]
It follows that $(yz)^q\ne0$ in $B_2$ whenever $q<2m$. Modulo $x$, the degree-two part of $(yz)$ forces some $b\in\G_2$ to have the form $\lambda yz+xL$ with $\lambda\in\mathbb F_p^\times$ and $L$ linear. Taking $W=1$ gives $[b,U]_q=2\lambda^q(yz)^q\ne0$ in $B_2$ for each such $q$. Conversely, $E$ preserves $(x,yz)$, so $(Eb)^q=0$ in $B_2$ for all $b\in(x,yz)$ when $q\ge2m$. The middle step therefore holds precisely for $q\ge2m$.

The obstruction for $q<2m$ also persists if we change the ordered homogeneous generating triple of the same ideal $I$ while keeping the degrees nondecreasing. Indeed, the degrees $2,m+1,m+2$ are distinct and the classes of the three relations form a basis of $I/(x,y,z)I$ since $I$ has height three. Thus the first two new equations have the form $\lambda_1x^2,\lambda_2 h+x^2L_1$ with $\lambda_1,\lambda_2\in\mathbb F_p^\times$ and $L_1\in S_{m-1}$. The rings $B_1,B_2$ are unchanged. On columns with $U_x=0$ the new middle equation gives $\lambda_2^q[h,U]_q=0$, so the same column with $W=1$ still violates \eqref{transfer}.

\smallskip\noindent
\emph{The first and last steps.}
At $j=0$, $[x^2,U]_q=0$ in $S$ forces $U_x=0$, so $[xa,U]_q=x^q[a,U]_q\in(x^2)$ for every $a\in S$. At $j=2$, $\G_2$ contains a nonzero scalar multiple of $x$ and an element $\lambda yz+xL$ as above. By \eqref{twistedproduct}, their equations imply $U_x=[yz,U]_q=0$ even for $q=p$. Using $g$ gives
\[
   \begin{pmatrix}z^q&y^q\\ y^{(m+1)q}&z^{(m+1)q}\end{pmatrix}
   \binom{U_y}{U_z}=0 .
\]
The determinant is $z^{(m+2)q}-y^{(m+2)q}$. Its square is $g^{2q}$ since $(m+2)q\ge 2m$ gives $(yz)^{(m+2)q}=0$. Since $g$ is a nonzerodivisor in $B_2$ by Lemma~\ref{free}, the adjugate gives $U_y=U_z=0$. Both steps thus hold for all $q$. As $p^r<2m\le p^{r+1}$, the middle step proves \eqref{minimumq}.

\smallskip\noindent
\emph{Divisibility before and after reduction.}
At $j=1$ the reduced generic fibre is $\mathbb F_p(y,z)$, with parameters $t=y^mz$ and $g$. Write $\dd(yz)=\alpha\,\dd t+c\,\dd g$. Since $E(t)=0$ and $E(g)=g$, evaluation on $E$ gives
\[
             c=2yz/g,\qquad c^{p^r}=t\,\frac{2yz^m}{g^{m+1}}\in tR_{\red}.
\]
The nilradical of $T$ is generated by $x$ and has square zero, so $\Phi_p$ is well defined. Nevertheless,
\[
         \Phi_{p^r}(c)=\frac{2(yz)^{p^r}}{g^{p^r}}\notin hR,\qquad
         \Phi_{p^{r+1}}(c)=\Phi_p(c^{p^r})\in h^p R .
\]
Indeed, $g$ is a unit in $R$ and the class of $(yz)^{p^r}$ stays nonzero in $R/hR$ by \eqref{hinject}. For the second assertion, $2yz^m/g^{m+1}$ lifts to $R$ by the same formula. When $p=3$ and $r=1$ this gives $c=-yz/g$, $\Phi_3(c)\notin hR$ and $\Phi_9(c)\in h^3R$.

\smallskip\noindent
\emph{The role of the two quantifiers.}
If we keep the same radical generators but restrict the test to \eqref{testdegrees}, then $q=p$ suffices. In the standard grading every nonzero entry must be homogeneous of degree $q-\rho'<q$. But each nonzero solution at the middle step has a nonzero entry divisible by $y^q$ or $z^q$, so no such solution occurs in the induction. In particular the column used above with $W=1$ has degree exactly $q$.

Alternatively, retain all columns and use the freedom in Proposition~\ref{division} to take
\[
        \Fam_1=\{x\},\qquad \Fam_2=\{x,y^mz,yz^m\}.
\]
The second set generates a proper subideal of $(x,yz)$ with the same radical. Now $q=p$ works at all three steps. The first step is unchanged. At the middle step $E$ kills both degree-$(m+1)$ monomials, so their pairings vanish by \eqref{eulerpair}. At the last step $U_x=0$. Put $b_*=y^mz+yz^m$ and let $M_*$ be the Jacobian matrix of $(b_*,g)$ with respect to $(y,z)$. Restricting to the two axes gives
\[
     \det M_*\equiv z^{2m+1}-y^{2m+1}\pmod{(x,yz)} .
\]
Since $m+2$ is even, $(\det M_*)^{m+2}-g^{2m+1}$ is nilpotent in $B_2$. If $(\det M_*)a=0$, multiplying $a$ by a sufficiently high power of this difference gives $g^{(2m+1)N}a=0$ for some $N\ge1$, hence $a=0$. The equations for $b_*$ and $g$ have determinant $(\det M_*)^p$, a nonzerodivisor. They force $U_y=U_z=0$. This proves that $q=p$ suffices for these auxiliary sets, even with all columns allowed. The minimum in \eqref{minimumq} concerns the full implication for homogeneous generators of the radicals in the stated order.
\end{example}

\bigskip\noindent
\textbf{AI use declaration.}
The author used ChatGPT~6.3 to develop the examples on inseparable residue extensions, normalization and Frobenius powers (Examples~\ref{insep}, \ref{nonnormal} and~\ref{leastpower}), to check the valuation estimates in Proposition~\ref{local} and the induction in Proposition~\ref{division}, and to compute derivations in the finite-field examples. It assisted with proof drafts, including specialization in Section~\ref{specsection} and Appendix~\ref{second} and the spectral sequence argument in Lemma~\ref{meierlemma}. During revision, ChatGPT suggested the construction and proof in Example~\ref{four}, helped revise the exposition and checked citations against the available sources. The author takes responsibility for the mathematics and the references.

\end{document}